\documentclass[11pt,a4paper,reqno]{amsart}

\usepackage[margin=25mm,headsep=6mm]{geometry}
\usepackage{amssymb}
\usepackage[unicode,hidelinks]{hyperref}
\hypersetup{pdftitle={Weighted Bounds and Sharp Annular Estimates for Non-standard Singular Integrals with Rough Kernels},
 pdfkeywords={Rough singular integrals, BMO gradients, Muckenhoupt weights, maximal truncations, annular square functions},
 pdfauthor={Peiyao Liu, Xiangxing Tao, and Songyan Zhang}}

\numberwithin{equation}{section}
\newtheorem{theorem}{Theorem}[section]
\newtheorem{proposition}[theorem]{Proposition}
\newtheorem{lemma}[theorem]{Lemma}
\theoremstyle{remark}
\newtheorem{remark}[theorem]{Remark}

\newcommand{\step}[1]{\par\addvspace{.5\baselineskip}%
  \noindent\textit{#1.}\enspace\ignorespaces}
\newcommand{\R}{\mathbb R}
\newcommand{\Sn}{\mathbb S^{n-1}}
\newcommand{\BMO}{\mathrm{BMO}}
\newcommand{\TN}{T_{\Omega,A}^{N,M}}
\newcommand{\Ta}{\widetilde T_{\Omega,A}^{N,M}}
\newcommand{\Lpw}{L^p(w)}
\newcommand{\Lpv}{L^{p'}(v)}
\newcommand{\dnu}{\,d\nu(s,t)}

\begin{document}

\title[Weighted bounds and sharp annular estimates]
  {Weighted Bounds and Sharp Annular Estimates for
   Non-standard Singular Integrals with Rough Kernels}

\author[P. Liu]{Peiyao Liu}
\address[Peiyao Liu]{School of Sciences, Zhejiang University of Science
  and Technology, Hangzhou 310023, P. R. China}
\email{\href{mailto:1316611582@qq.com}{1316611582@qq.com}}

\author[X. Tao]{Xiangxing Tao}
\address[Xiangxing Tao]{School of Sciences, Zhejiang University of Science
  and Technology, Hangzhou 310023, P. R. China}
\email{\href{mailto:hzxxtao@163.com}{hzxxtao@163.com}}

\author[S. Zhang]{Songyan Zhang}
\address[Songyan Zhang]{School of Economics, Zhejiang University of Science
  and Technology, Hangzhou 310023, P. R. China}
\email{\href{mailto:syzh201@163.com}{syzh201@163.com}}

%\thanks{Xiangxing Tao is the corresponding author.}

\begin{abstract}
We prove weighted bounds for non-standard singular integrals
whose symbols have gradients of bounded mean oscillation (BMO) and whose
rough angular kernels have vanishing first moments.
The estimates cover two dual Muckenhoupt ranges, including their $A_1$
endpoints. A joint reverse H\"older condition admits a strictly larger
class of weights and controls maximal truncations even for weak $L^q$
kernels, $1<q<\infty$. The threshold is sharp for a family of variable
power weights, yet reflecting the weight can restore boundedness.
Without moment conditions we determine the sharp power of the relative
scale and the square-root logarithmic correction for localized annular
operators, their corrected adjoints and a square function with independent
averaging scales. A single $L^{q,1}$ kernel rules out any smaller logarithmic
exponent. For the same symbol, two equimeasurable weak $L^q$ kernels
give distinct sharp decay rates for the square function.
\end{abstract}

\maketitle

% Main text
\section{Introduction}

Let $n\ge2$ and let $\sigma$ denote surface measure on the unit
sphere $\Sn$ in $\R^n$. Unless otherwise stated, $\Omega$ is real,
homogeneous of degree zero and satisfies the first-order moment condition
\begin{equation}\label{eq:1.1}
\int_{\mathbb S^{n-1}}\Omega(\theta)\theta_j\,d\sigma(\theta)=0,
\qquad j=1,\ldots,n.
\end{equation}
For a real-valued $A\in W_{\mathrm{loc}}^{1,1}(\R^n)$ with
$\nabla A\in\BMO(\R^n)$, we consider the non-standard singular integral
\begin{equation}\label{eq:1.2}
T_{\Omega,A}f(x)=\operatorname{p.v.}\int_{\mathbb R^n}
\frac{\Omega(x-y)}{|x-y|^{n+1}}
\big[A(x)-A(y)-\nabla A(y)\cdot(x-y)\big]f(y)\,dy.
\end{equation}
Here $\operatorname{p.v.}$ denotes the limit with $|x-y|>\epsilon$ as
$\epsilon\downarrow0$ for test functions. Denote the Taylor remainder
in brackets by $R_A(x,y)$. For an axis-parallel cube $I$ write
$m_I b=|I|^{-1}\int_I b$. A locally integrable function $b$ has bounded
mean oscillation if $\|b\|_{\BMO}=\sup_I m_I(|b-m_I b|)<\infty$.
For gradients we sum the component seminorms.
Calder\'on's commutator theorem~\cite{Calderon1965} gives $L^p$
bounds for commutators involving first differences of Lipschitz
functions (see also \cite{Hofmann1990} for weighted estimates).
Subtracting the linear term in \eqref{eq:1.2} makes the operator
invariant under the addition of affine functions to $A$. This
cancellation is essential when $\nabla A\in\BMO$, since even the
factor multiplying $\Omega$ can fail the Calder\'on--Zygmund size
condition (see Section~\ref{sec:threshold}).
Cohen~\cite{Cohen1981} treated Lipschitz angular kernels by a
good-$\lambda$ inequality. Using a non-standard $T1$ theorem,
Hofmann~\cite{Hofmann1994} proved unweighted $L^p$ boundedness
for $\Omega\in L^q(\Sn)$, $q>1$, and $L^p(w)$ boundedness for
all $w\in A_p$ when $\Omega$ is bounded.

For $\Omega\in L(\log L)^2(\Sn)$, Tao and Hu~\cite{TaoHu2022}
proved unweighted $L^p$ bounds for the maximal truncation of
\eqref{eq:1.2}. Under the same angular condition,
Hu, Tao, Wang and Xue~\cite[Theorem~1.3]{HuTaoWangXue2024}
obtained $L^p$ bounds for $T_{\Omega,A}$ with explicit dependence on $p$.
For bounded $\Omega$ they also derived quantitative weighted bounds
by bilinear sparse domination~\cite[Theorem~1.3]{HuTaoWangXue2026}.
Chen, Hu and Tao~\cite{ChenHuTao2024} studied $L^p$ boundedness
under the directional integrability condition of Grafakos and
Stefanov~\cite{GrafakosStefanov1998}.

For unbounded $\Omega$, how much angular integrability is needed
for a given weight, and does the same condition control maximal
truncations? The two questions meet at the level of a single annulus.
An angular kernel can concentrate near an equator, where radial
oscillation gives little decay. We quantify the resulting loss,
show how to sum the errors over all annuli, and test the weight
condition on thin slabs aligned with that equator.

Our first result concerns the principal value. Write $r'=r/(r-1)$
for $1<r<\infty$. A weight is a locally integrable function
$w$ with $0<w<\infty$ a.e. The Muckenhoupt classes $A_p$ and $A_1$
are defined by the finiteness of the respective characteristics
\cite{GarciaRubio1985,Muckenhoupt1972}
\[
 [w]_{A_p}=\sup_I (m_I w)\big(m_I(w^{1-p'})\big)^{p-1}\quad (1<p<\infty),
 \qquad [w]_{A_1}=\sup_I\frac{m_I w}{\operatorname*{ess\,inf}_{I} w}.
\]
For $1<p<\infty$, write $L^p(w)=L^p(\R^n,w\,dx)$ and put $v=w^{1-p'}$.
Then $w\in A_p$ if and only if $v\in A_{p'}$. In this case
$[v]_{A_{p'}}=[w]_{A_p}^{1/(p-1)}$ and $v$ is the dual weight for
$L^p(w)$ under the Lebesgue pairing.

\begin{theorem}\label{thm:1.1}
Let $\Omega\in L^q(\Sn)$, $1<q<\infty$, be real and homogeneous
of degree zero, and suppose that \eqref{eq:1.1} holds.
Let $A\in W_{\mathrm{loc}}^{1,1}(\R^n)$ be real-valued with
$\nabla A\in\BMO(\R^n)$. Then $T_{\Omega,A}$, initially defined
by \eqref{eq:1.2} on $C_c^\infty(\R^n)$, extends to a bounded
operator on $L^p(w)$ in either of the following cases.
\begin{enumerate}
\item[(i)]
$q'\leq p<\infty$ and $w\in A_{p/q'}$.
\item[(ii)]
$1<p\leq q$ and $w=v^{1-p}$, where
$v\in A_{p'/q'}$.
\end{enumerate}
In either case, we have
\begin{equation}\label{eq:1.3}
\|T_{\Omega,A}f\|_{L^p(w)}
\leq C\|\Omega\|_{L^q(\mathbb S^{n-1})}
\|\nabla A\|_{\mathrm{BMO}}
\|f\|_{L^p(w)},
\end{equation}
where $C$ depends only on $n$, $p$, $q$
and the corresponding Muckenhoupt characteristic.
\end{theorem}

Theorem~\ref{thm:1.1} extends two familiar weight ranges for rough
homogeneous convolutions (see \cite[p.~1258]{CondeEtAl2017}) to
the operator in \eqref{eq:1.2}. The endpoints are $w\in A_1$ at
$p=q'$ in {\rm(i)} and $v\in A_1$ at $p=q$ in {\rm(ii)}.
Although the weight conditions are dual, passing to the adjoint
moves the gradient from the input to the output point.
We isolate that term before summing the annuli. Interpolation in
the angular variable then gives both endpoints and uniform bounds
for finite sums. Remark~\ref{rm:comparison} gives a shorter argument
for the principal value alone.

To see how the angular kernel affects the estimates, we measure the
output of a single annulus at a finer scale $s$. With the radial
cutoff $\varphi$ and the self-adjoint Littlewood--Paley operator $Q_s$
of Section~2, let $T_{\Omega,A;j}$ be the part of \eqref{eq:1.2} with
cutoff $\varphi(2^{-j}|x-y|)$. The relative scale is $\lambda=s/2^j$.
Write
$\widetilde T_{\Omega,A;j}=T_{\Omega,A;j}^*$ and set
\[
 \begin{aligned}
 \vec S_jh(x)&=-\int_{\R^n}\frac{z\,\Omega(-z)}{|z|^{n+1}}
                  \varphi(2^{-j}|z|)h(x-z)\,dz,\\
 G_{s,j}h&=Q_s\widetilde T_{\Omega,A;j}h+
                 (Q_s\nabla A)\cdot\vec S_jh .
 \end{aligned}
\]
The correction cancels the term in which $Q_s$ acts on the output
gradient alone (see \eqref{eq:gradient-split}).
For $0<\lambda\le1$ and $1<q<\infty$, write
\[
 L(\lambda)=1+\log(1/\lambda),\qquad
 D_q(\lambda)=\lambda^{1/q'}\sqrt{L(\lambda)} .
\]
For the data $(\Omega,A)$ let
\[
 N_T(s,j)=\|Q_sT_{\Omega,A;j}\|_{2\to2},\qquad
 N_G(s,j)=\|G_{s,j}\|_{2\to2}.
\]

The averaging operator $P_s=\int_s^\infty Q_t^2\,dt/t$ has a smooth
kernel of integral one supported in $B(0,2s)$. Write
$E_s=\mathrm{Id}-P_s$ for the averaging error. For $T_j=T_{\Omega,A;j}$ define
\[
 Z_\lambda f=\sup_j|E_{\lambda 2^j}T_jf|,\qquad
 \mathcal S_\lambda f=
 \left(\sum_{j\in\mathbb Z}\sup_{0<r\le\lambda}
        |E_{r2^j}T_jf|^2\right)^{1/2}.
\]
In $\mathcal S_\lambda$ the averaging scale can vary independently
with $j$ and $x$. In particular, $Z_\lambda f\le\mathcal S_\lambda f$.
Superscripts indicate the data $(\Omega,A)$ when needed. For a sublinear
operator $X$ we write $\|X\|_{2\to2}=\sup_{\|f\|_2\le1}\|Xf\|_2$.
We use the following conventions for the $L^{q,1}$ norm and the weak $L^q$ quasi-norm.
\[
 \|\Omega\|_{q,1}=\int_0^\infty\sigma\{|\Omega|>t\}^{1/q}\,dt,\qquad
 \|\Omega\|_{q,\infty}=\sup_{t>0}t\,\sigma\{|\Omega|>t\}^{1/q}.
\]
Thus $\|\Omega\|_{q,\infty}\le\|\Omega\|_q\le\|\Omega\|_{q,1}$.

\begin{theorem}[Sharp annular decay and square function]\label{thm:critical}
Let $n\ge2$, $1<q<\infty$ and let $A$ be as in
Theorem~\ref{thm:1.1}. Fix the cutoffs of Section~2.
No moment condition is required.

\noindent\textup{(i) Single annuli.} For every real $\Omega\in L^q(\Sn)$ and $0<s\le 2^j$, we have
\begin{equation}\label{eq:critical}
 N_T(s,j)+N_G(s,j)
 \le C_q\|\nabla A\|_{\BMO}\|\Omega\|_q D_q(s/2^j).
\end{equation}
For $\Omega\in L^{q,\infty}(\Sn)$ the same bound holds with
$\|\Omega\|_{q,\infty}$ in place of $\|\Omega\|_q$
(see Remark~\ref{rm:weak}).

For every sufficiently large integer $m$, one can choose a
nonnegative even kernel $\Omega_m$ and a smooth real symbol $A_m$
with
$\|\Omega_m\|_{q,1}+\|\nabla A_m\|_{\BMO}\le C$ such that, at
$j=0$ and $\lambda_m=2^{-m}$,
\begin{equation}\label{eq:critical-lower}
 \min\big\{\|Q_{\lambda_m}T_{\Omega_m,A_m;0}\|_{2\to2},
             \|G_{\lambda_m,0}^{(m)}\|_{2\to2}\big\}
 \ge c_q\,\lambda_m^{1/q'}\sqrt{m}.
\end{equation}
Here $G^{(m)}$ is formed with the same data $(\Omega_m,A_m)$.

\noindent\textup{(ii) Fixed kernels.} For each fixed $\Omega\in L^q(\Sn)$,
as $\lambda\downarrow0$,
\begin{equation}\label{eq:fixed-small}
 \sup_{\substack{j\in\mathbb Z\\\|\nabla A\|_{\BMO}\le1}}
 \frac{N_T(\lambda 2^j,j)+N_G(\lambda 2^j,j)}{D_q(\lambda)}
 \longrightarrow 0 .
\end{equation}
Nevertheless, one can fix a nonnegative even $\Omega\in L^{q,1}(\Sn)$
and a smooth real $A$ with $\nabla A\in\BMO$ such that, for every
$\gamma<1/2$,
\begin{equation}\label{eq:fixed-large}
 \limsup_{s\downarrow0}
 \frac{\min\{N_T(s,0),N_G(s,0)\}}{s^{1/q'}L(s)^\gamma}=\infty .
\end{equation}

\noindent\textup{(iii) Square function.} For all sufficiently small
$\lambda>0$, with $B=\|\nabla A\|_{\BMO}$,
\begin{equation*}\tag{1.7a}\label{eq:square-sharp}
 c_qD_q(\lambda)\le
 \sup_{\substack{\|\Omega\|_{q,1}\le1\\B\le1}}\|Z_\lambda\|_{2\to2}
 \le \sup_{\substack{\|\Omega\|_{q,\infty}\le1\\B\le1}}
          \|\mathcal S_\lambda\|_{2\to2}
 \le C_qD_q(\lambda).
\end{equation*}
The upper bound holds for all $0<\lambda\le1$. The lower bound
uses only $j=0$, with a nonnegative even kernel and a smooth symbol
that may depend on $\lambda$. For each fixed $\Omega\in L^q$,
\[
 \sup_{B\le1}\|\mathcal S_\lambda\|_{2\to2}=o(D_q(\lambda))
 \qquad(\lambda\downarrow0).
\]
The fixed pair in \textup{(ii)} can be chosen so that
\eqref{eq:fixed-large} also holds with $\|Z_s\|_{2\to2}$ in the
numerator for every $\gamma<1/2$.
\end{theorem}

For bounded $\Omega$, Hofmann~\cite{Hofmann1994} proved power decay
for $Q_sT_{\Omega,A;j}$ (see also \cite[p.~716, (20)]{HuXia2026}).
Theorem~\ref{thm:critical} identifies both the power and the
logarithmic correction for finite $q$. The upper bound holds on the
weak $L^q$ unit ball, and the smaller $L^{q,1}$ unit ball already
gives the matching lower bound. The distinction between
\eqref{eq:fixed-small} and \eqref{eq:fixed-large} is important.
For each fixed $L^q$ kernel the normalized norms tend to zero.
Even for a single $L^{q,1}$ kernel, however, they need not be
$O(L(\lambda)^{-\delta})$ for any $\delta>0$.

For a fixed weak $L^q$ kernel, the normalized square function norm
can have zero lower limit and positive upper limit
(Remark~\ref{rm:fixed-square}). Even the distribution of $|\Omega|$
does not determine whether that norm tends to zero.
In Proposition~\ref{prop:equi} the first kernel concentrates near one
equator and attains the critical order at every small scale. Keeping only the even-indexed
bits of a uniform angular coordinate redistributes the kernel values
and improves the decay exponent.
For this second kernel the logarithmic factor is $\sqrt{L(\lambda)}$ in
dimensions $n\ge3$. In dimension two the lacunary gradient couples many
disjoint frequency windows, yielding the full factor $L(\lambda)$.

The two factors in $D_q(\lambda)$ have different origins.
Concentration of the multiplier integral near an equator accounts for
$\lambda^{1/q'}$. Second differences of $A$ control the dyadic
increments of a smoothed directional derivative, giving a subgaussian
tail at scale $\sqrt{L(\lambda)}$. To combine these estimates,
Proposition~\ref{prop:shell} keeps the scalar product with the vector
multiplier intact. When the frequency is nearly parallel to the
gradient fluctuation, the tangential component is nearly orthogonal
to that fluctuation. This observation is particularly useful for
$q>2$. A lacunary sum in a tangential direction on a thin slab
realizes both factors simultaneously.

Hu, Tao, Wang and Xue~\cite[Theorem~2.5]{HuTaoWangXue2026} smooth
each annular kernel before multiplying by the Taylor remainder and
estimate the error after summation. In \eqref{eq:square-sharp} we
smooth the entire output and take the supremum on each annulus
before summing squares. Localizing the output at a fixed relative
frequency first avoids a possible loss of $\sqrt{L(\lambda)}$ from
overlapping input scales. The smoothing parameter here differs
from the truncation radius in the jump inequalities of Chen, Ding,
Hong and Xiao~\cite[Theorem~1.1]{ChenDingHongXiao} for classical
Calder\'on commutators.

We now turn to maximal truncations. Uniform bounds for $T_{\Omega,A}^{N,M}=\sum_{j=N}^M T_j$ control each
fixed sum. To estimate a maximal truncation we must also allow the
two radii to depend on the point $x$.
For $0<\rho<L$, let $T_{\rho,L}f$ denote the integral in \eqref{eq:1.2} over
$\rho<|x-y|<L$, and put
\[
 T^\#_{\Omega,A}f(x)=\sup_{0<\rho<L<\infty}|T_{\rho,L}f(x)|.
\]
We also consider the associated positive maximal function
\[
 \mathcal M_{\Omega,A} f(x)=\sup_{R>0}R^{-n}\int_{|x-y|<R}
 \frac{|\Omega(x-y) R_A(x,y)|}{|x-y|}|f(y)|\,dy ,
\]
where $R_A$ is as in \eqref{eq:1.2}. For $1<h<\infty$ we say that
$w$ satisfies the reverse H\"older inequality $w\in RH_h$ if
$[w]_{RH_h}:=\sup_I (m_I(w^h))^{1/h}/(m_I w)<\infty$.

\begin{theorem}[Maximal truncations]\label{thm:max}
Let $A$ be as in Theorem~\ref{thm:1.1}. Suppose that
$\Omega\in L^{q,\infty}(\Sn)$, $1<q<\infty$, is real, homogeneous
of degree zero and satisfies \eqref{eq:1.1}. Let $1<p<\infty$, $w\in A_p$ and $v=w^{1-p'}$.
Suppose that for some finite $h,k>1$,
\begin{equation}\label{eq:RHpair}
 w\in RH_h,\qquad v\in RH_k,\qquad
 \frac{1}{ph}+\frac{1}{p'k}<\frac1{q'} .
\end{equation}
Then
\begin{equation}\label{eq:maximal}
 \|T^\#_{\Omega,A} f\|_{L^p(w)}
 \le C\|\nabla A\|_{\BMO}\|\Omega\|_{q,\infty}\|f\|_{L^p(w)} .
\end{equation}
For every $f\in L^p(w)$, $T_{\rho,L}f$ converges almost everywhere
and in $L^p(w)$ to $T_{\Omega,A}f$ as $\rho\downarrow0$ and
$L\uparrow\infty$ independently. The integral converges absolutely at infinity for almost every $x$.
Estimate \eqref{eq:maximal} also holds for $T_{\Omega,A}$,
$\sup_{\rho>0}|T^\rho_{\Omega,A}f|$ and
$\sup_{N\le M}|T_{\Omega,A}^{N,M}f|$, where
$T^\rho_{\Omega,A}f=\lim_{L\to\infty}T_{\rho,L}f$.
For $\mathcal M_{\Omega,A}$ the bound holds even without
\eqref{eq:1.1}. The constant may depend on $n,p,q,h,k$ and the weight characteristics
in the hypotheses.
\end{theorem}

Theorem~\ref{thm:max} allows a stronger reverse H\"older inequality
for one weight to compensate for a weaker one for its dual.
To see how Theorem~\ref{thm:critical} enters the maximal estimate,
compare each annular tail with a local average of the full operator. The error
at relative scale $2^{-\ell}$ is controlled by $Z_{2^{-\ell}}$.
The decay in \eqref{eq:square-sharp} yields summability after
interpolation. Choosing the same two radii for all angular pieces
at each point then gives \eqref{eq:maximal}.

For each fixed $1<p,q<\infty$, the class of weights $w\in A_p$
satisfying \eqref{eq:RHpair} strictly contains the union of the two
weight classes in Theorem~\ref{thm:1.1} and the classical class
defined by $w^{q'}\in A_p$ (see \cite[p.~1258]{CondeEtAl2017}).
A branch is understood to be empty if its restriction on $p$ fails.
Indeed, for $p>q'$ and $w\in A_{p/q'}$ we have $w\in A_p$ and
$v\in RH_k$ with $k=(p-1)/(p/q'-1)$. Taking any $h>1$ with $w\in RH_h$ gives
\[
 \frac1{ph}+\frac1{p'k}
 =\frac1{q'}-\frac{1-1/h}{p}<\frac1{q'} .
\]
At $p=q'$, $w\in A_1$ allows arbitrarily large finite $k$.
Interchanging $(p,w)$ and $(p',v)$ gives the second branch, including
$p=q$ (Lemma~\ref{lm:transfer}). Section~6.3 treats $w^{q'}\in A_p$,
and Section~\ref{sec:threshold} gives a single weight outside all
three classes for each pair $p,q$.

For $1<q<2$ this also fills the gap $q<p<q'$ in Theorem~\ref{thm:1.1},
for instance with $w=1$. For $q\ge2$ the two branches already cover all
$1<p<\infty$, but the gain in weights remains strict. Thus
\eqref{eq:maximal} implies \eqref{eq:1.3} by passage to the principal
value and $\|\Omega\|_{q,\infty}\le\|\Omega\|_q$. In the proof we first
establish uniform bounds for finite sums in Section~4 and then use
them in Section~6 to control maximal truncations.

To examine the boundary of \eqref{eq:RHpair}, define for $w\in A_p$
and $v=w^{1-p'}$, with $1/\infty=0$,
\[
 h_*(w)=\sup\{t>1:w\in RH_t\},\qquad
 \mathfrak e_p(w)=\frac1{p h_*(w)}+\frac1{p'h_*(v)} .
\]
Approximating the suprema from below shows that \eqref{eq:RHpair}
holds for some finite $h,k>1$ precisely when $\mathfrak e_p(w)<1/q'$.
If $w\in RH_h$ and $v\in RH_k$ for finite $h,k>1$ with
$1/(ph)+1/(p'k)=1/q'$, self-improvement gives a pair of larger
exponents satisfying \eqref{eq:RHpair}. The critical case is
$\mathfrak e_p(w)=1/q'$ itself.

Fix $r_0\in(1/4,1)$ with $\varphi(r_0)>0$. Let $0<\alpha<1$,
$0<\beta<p-1$ and let $\gamma:\R\to[-\alpha,\beta]$ be Lipschitz,
equal to $\beta$ on $(-\infty,r_0/4]$ and to $-\alpha$ on
$[3r_0/4,\infty)$. For $D\subset\mathbb R$ put
$d_D(t)=\min\{1,\operatorname{dist}(t,D)\}$ and set
\[
 d=d_{100\mathbb Z},\qquad d_+=d_{100\mathbb N_+},\qquad
 d_-(t)=d_+(-t),\qquad \mathbb N_+=\{1,2,\ldots\}.
\]
Write $w_\gamma(x)=d(x_n)^{\gamma(x_1)}$ and
$w_\pm(x)=d_\pm(x_n)^{\gamma(x_1)}$, assigning value one wherever the corresponding distance vanishes.

\begin{theorem}[A sharp threshold and reflected weights]\label{thm:threshold}
Let $n\ge2$ and $1<p,q<\infty$. All three weights belong to $A_p$
and have $\mathfrak e_p=(\alpha+\beta)/p$. For each $q$ one can fix
a nonnegative even $\Omega\in L^{q,1}(\Sn)$ and a real
$A\in C^\infty\cap L^\infty$ with $\nabla A\in\BMO$,
independently of $p,\alpha,\beta,\gamma$, so that the following holds. For every $S$ in
\[
 \{T_{\Omega,A},\,T^\#_{\Omega,A},\,T_{\Omega,A;0},\,\mathcal M_{\Omega,A}\}
\]
and either $w=w_\gamma$ or $w=w_+$, $S$ is bounded on $L^p(w)$
if and only if $\alpha+\beta<p/q'$. All four are bounded on
$L^p(w_-)$ throughout the stated parameter range.
\end{theorem}

Theorem~\ref{thm:threshold} shows what the index $\mathfrak e_p(w)$
can and cannot tell us. For $w_\gamma$ and $w_+$ the
strict threshold in Theorem~\ref{thm:max} is sharp. At $\alpha+\beta=p/q'$ the
weight gain on the two test slabs cancels the power decay in
Theorem~\ref{thm:critical}. The remaining logarithmic factor forces
unboundedness even on one annulus. Reflection moves the singular layers of $w_+$ away from the support
of $A$ and preserves every Muckenhoupt and reverse H\"older
characteristic of the weight and its dual. The opposite conclusions
for $w_+$ and $w_-$ at and above the threshold show that these
characteristics alone cannot decide boundedness for that pair.

\section{Preliminaries}

Let $\ell(I)$ denote the side length of $I$, $\lambda I$ its concentric
dilate and $\chi_E$ the indicator of $E$. We use the Hardy--Littlewood
maximal operator $\mathsf M f(x)=\sup_{I\ni x}m_I(|f|)$ and put
$\mathsf M_r f=(\mathsf M(|f|^r))^{1/r}$ for $1\le r<\infty$.
Our Fourier transform uses the phase $e^{-2\pi i x\cdot\xi}$.
Set
\[
 B=\|\nabla A\|_{\BMO}=\sum_{k=1}^n\|\partial_k A\|_{\BMO},
 \qquad R_A(x,y)=A(x)-A(y)-\nabla A(y)\cdot(x-y).
\]
Unless otherwise stated, $C$ and the implicit constants in $\lesssim$
may depend on the dimension, exponents, weight characteristics and fixed
cutoffs, but are independent of $A$, the angular kernel and all scale
and truncation parameters.

Set $K_{\Omega,A}(x,y)=\Omega(x-y)R_A(x,y)/|x-y|^{n+1}$.
A tilde denotes the adjoint with respect to Lebesgue measure, so
$\widetilde K_{\Omega,A}(x,y)=K_{\Omega,A}(y,x)$.
Fix a nonnegative function
$\varphi\in C_0^\infty((1/4,1))$ satisfying
\[
\sum_{j\in\mathbb Z}\varphi(2^{-j}r)=1,
\qquad r>0.
\]
For each $j\in\mathbb Z$, define
\begin{equation}\label{eq:annular-kernel}
K_{\Omega,A;j}(x,y)
=K_{\Omega,A}(x,y)\varphi(2^{-j}|x-y|),
\end{equation}
and let $T_{\Omega,A;j}$ be the integral operator associated
with this kernel. Only the argument of $\varphi$ is rescaled.
We read \cite[Lemma~2.3]{HuTaoWangXue2024} with the cutoff
$\phi_j(x)=\phi(2^{-j}x)$, as on pp.~6 and~26 of that paper.
In their notation for dimension $d$, the additional factor $2^{-jd}$
printed before (2.3) on p.~7 would give
$S(2x)=2^{-d}S(x)$ for $S(x)=\sum_j2^{-jd}\phi(2^{-j}x)$, which
is incompatible with $S(x)=1$ for $x\ne0$. Our estimates use
\eqref{eq:annular-kernel} directly.

For integers $N\leq M$, define the finite annular sums
\[
T_{\Omega,A}^{N,M}=\sum_{j=N}^M T_{\Omega,A;j},
\qquad
K_{\Omega,A}^{N,M}=\sum_{j=N}^M K_{\Omega,A;j}.
\]
The corresponding radial cutoffs are
\[
 L_J(r)=\sum_{j\le J}\varphi(2^{-j}r)=L_0(2^{-J}r),
 \qquad \Phi_{N,M}=L_M-L_{N-1}.
\]
The partition of unity gives $L_0=1$ on $(0,1/2]$ and
$L_0=0$ on $[1,\infty)$. In particular,
\[
 0\le\Phi_{N,M}(r)=\sum_{j=N}^M\varphi(2^{-j}r)\le1,\qquad
 \|\Phi_{N,M}'\|_1\le\|L_M'\|_1+\|L_{N-1}'\|_1=2\|L_0'\|_1.
\]
Only the two boundary scales enter the variation bound.

For a nonzero real radial $\psi\in C_0^\infty(B(0,1))$ of integral zero,
put $Q_sf=\psi_s*f$, $\psi_s(x)=s^{-n}\psi(x/s)$. Normalize $\psi$ by
\begin{equation}\label{eq:normalization}
 \int_0^\infty|\widehat\psi(t\xi)|^2\,\frac{dt}{t}=1
 \qquad(\xi\ne0).
\end{equation}
Then $Q_s^*=Q_s$ and
\begin{equation}\label{eq:reproducing}
 \int_0^\infty Q_s^2f\,\frac{ds}{s}=f \quad\text{in } L^2.
\end{equation}
For $1<r<\infty$, $U\in A_r$ and $i=1,2$ we use
\[
 \left\|\left(\int_0^\infty |Q_t^i f|^2\,\frac{dt}{t}\right)^{1/2}
 \right\|_{L^r(U)}\lesssim\|f\|_{L^r(U)} .
\]
These estimates follow from Sato~\cite[Theorem~1]{Sato1998}
applied to $\psi$ and $\psi*\psi$, both smooth, compactly supported
kernels of integral zero. The constants are uniform for bounded
$[U]_{A_r}$ by weighted Calder\'on--Zygmund theory, since scaling
gives the standard size and gradient bounds in $L^2(dt/t)$.
Under the Lebesgue pairing, the dual weight is $U^{1-r'}$.

For $A_I(x)=A(x)-m_I(\nabla A)\cdot x$ we have
\begin{equation}\label{eq:affine}
\nabla A_I=\nabla A-m_I(\nabla A),
\qquad
R_{A_I}(x,y)=R_A(x,y).
\end{equation}
By John--Nirenberg~\cite{JohnNirenberg1961} and Poincar\'e,
$A\in W^{1,m}_{\rm loc}$ for every finite $m>1$. We take its
continuous representative. For $m>n$ and $x,y\in I$ we will use
\[
 \|\nabla A_I\|_{L^m(I)}\lesssim_m B|I|^{1/m},\qquad
 |A_I(x)-A_I(y)|\lesssim_m B\ell(I)^{n/m}|x-y|^{1-n/m},
\]
the second estimate following from Morrey's inequality.

\section{Annular estimates and weighted interpolation}

\subsection{Sharp decay for the operator and its corrected adjoint}\label{sec:single}
The two operators in \eqref{eq:critical} have the same difficult
term, a scalar product of a gradient fluctuation with a vector
convolution. We reduce both estimates to \eqref{eq:local-vector}
and prove the frequency estimate it requires in
Section~\ref{sec:shell}. Fix $j\in\mathbb Z$ and $0<s\le 2^j$. Set
$\lambda=2^{-j}s$ and $\tau=1/q'$. We may assume $B>0$, since
otherwise $A$ is affine.
\step{The multipliers and the angular integral}
Let $V_j$ and $S_{k,j}$ denote convolution with $v_j$ and
$\kappa_{k,j}$, respectively, where
\[
 v_j(z)=2^j\frac{\Omega(z)}{|z|^{n+1}}\varphi(2^{-j}|z|),
 \qquad
 \kappa_{k,j}(z)=2^{-j}z_k v_j(z),\quad 1\leq k\leq n .
\]
In particular $\|v_j\|_1+\sum_k\|\kappa_{k,j}\|_1\leq C\|\Omega\|_1$.
In polar coordinates $z=2^ju\theta$ the radial amplitudes are
$\varphi(u)/u^2$ and $\varphi(u)/u$. Integrating once by parts
when $2^j|\theta\cdot\xi|>1$ gives
\[
 |\widehat v_j(\xi)|+\sum_k|\widehat\kappa_{k,j}(\xi)|
 \lesssim \int_{\Sn}\frac{|\Omega(\theta)|}{1+2^j|\xi\cdot\theta|}\,d\sigma(\theta).
\]
For any unit vector $e$, the density of $t=e\cdot\theta$ is
$c_n(1-t^2)^{(n-3)/2}$, which is bounded on $|t|\le1/2$ even
when $n=2$. Thus, for $\rho\ge1$ and $q'>1$,
\[
 \int_{\Sn}(1+\rho|e\cdot\theta|)^{-q'}\,d\sigma(\theta)
 \lesssim \int_0^{1/2}(1+\rho t)^{-q'}\,dt+\rho^{-q'}
 \lesssim_q \rho^{-1}.
\]
Keeping the full denominator avoids the nonintegrable factor
$|t|^{-1}$ at the critical exponent. For $2^j|\xi|\ge1$ apply
H\"older's inequality with $e=\xi/|\xi|$ and $\rho=2^j|\xi|$.
For $2^j|\xi|<1$ use the $L^1$ bounds. In both cases,
\[
 |\widehat v_j(\xi)|+\sum_k|\widehat\kappa_{k,j}(\xi)|
 \le C_q\|\Omega\|_q(1+2^j|\xi|)^{-1/q'} .
\]
At low frequencies we use the cancellation of $\psi$ alone.
Since $0<\tau<1$, we have
\[
 |\widehat\psi(s\xi)|(1+2^j|\xi|)^{-\tau}
 \lesssim \min(1,s|\xi|)(1+2^j|\xi|)^{-\tau}
 \le\lambda^\tau.
\]
Thus Plancherel's theorem implies
\[
 \|Q_s V_j h\|_2+\sum_k\|Q_s S_{k,j}h\|_2
 \leq C_q\|\Omega\|_q\lambda^\tau\|h\|_2 .
\]
The multiplier of the translation difference
$F(\cdot+z)-F$ is also bounded by $C\min(1,s|\xi|)$ for $|z|\le s$.
Consequently,
\[
 \sup_{|z|\le s}\sum_k\|S_{k,j}h(\cdot+z)-S_{k,j}h\|_2
 \lesssim_q\|\Omega\|_q\lambda^\tau\|h\|_2.
\]

\step{Localization and the two terms involving $A$}
Partition $\mathbb R^n$ into half-open cubes $I$ of side length $2^j$, let
$h_I=h\chi_I$ and set $J=10I$. With $c_I$ the center of $I$, put
\[
 a_I(x)=A(x)-A(c_I)-m_J(\nabla A)\cdot(x-c_I).
\]
Then $A-a_I$ is affine, so $R_{a_I}=R_A$.
Take $m=nq>n$, so that $1-n/m=\tau$. John--Nirenberg gives
$\|\nabla a_I\|_{L^m(J)}\lesssim_q B\,2^{jn/m}$.
By Morrey's inequality, for $x,y\in J$,
\[
 |a_I(x)-a_I(y)|\lesssim_q B\,2^j(2^{-j}|x-y|)^\tau,
 \qquad \|a_I\|_{L^\infty(J)}\lesssim_q B\,2^j .
\]
The second bound uses $a_I(c_I)=0$. For $h\in C_c^\infty(\R^n)$,
the convolutions $V_jh_I$, $V_j(a_Ih_I)$ and
$S_{k,j}((\partial_k a_I)h_I)$ are supported in $3I$, and their
images under $Q_s$ in $5I$. Using $R_A=R_{a_I}$ and commuting
$Q_s$ past $a_I$ gives
\[
\begin{aligned}
 Q_sT_{\Omega,A;j}h_I
 ={}&2^{-j}\big\{a_I Q_s V_j h_I-Q_s V_j(a_Ih_I)
                      +[Q_s,a_I]V_j h_I\big\}\\
    &-\sum_{k=1}^n Q_s S_{k,j}\big((\partial_k a_I)h_I\big),
\end{aligned}
\]
where $[Q_s,a_I]F=Q_s(a_IF)-a_I Q_sF$. The first two terms inside the braces,
including the prefactor $2^{-j}$, have $L^2$ norms bounded by
$C_q B\|\Omega\|_q\lambda^\tau\|h_I\|_2$ by the multiplier estimates.
In the commutator the factor $a_I(y)-a_I(x)$ occurs with
$|x-y|\le s$. More precisely,
\[
 [Q_s,a_I]V_jh_I(x)=\int\psi_s(x-y)(a_I(y)-a_I(x))V_jh_I(y)\,dy .
\]
The oscillation bound and Young's inequality therefore give
\[
 2^{-j}\|[Q_s,a_I]V_jh_I\|_2
 \lesssim_q B\lambda^\tau\|\psi_s\|_1\|v_j\|_1\|h_I\|_2
 \lesssim_q B\|\Omega\|_q\lambda^\tau\|h_I\|_2 .
\]

\step{A local estimate for the gradient term}
We keep the sum over $k$ inside the norm to preserve the scalar product. For
$\Gamma\in L^q(\Sn)$ define the vector-valued convolution
\[
 \mathcal V_{\Gamma,s,j}g(x)=
 \int_{\Sn}\Gamma(\theta)\theta\int_{1/4}^1
 \frac{\varphi(u)}u (Q_sg)(x-2^ju\theta)\,du\,d\sigma(\theta).
\]
Let $b_I=m_{10I}(\nabla A)$, $d_I=\nabla A-b_I$ and
$d_{I,s}=\zeta_s*d_I$, where $\zeta\in C_c^\infty(B(0,1))$
is nonnegative with integral one and $\zeta_s(x)=s^{-n}\zeta(x/s)$.
We claim that, for $d=d_I$ and $d=d_{I,s}$ alike,
\begin{equation}\label{eq:local-vector}
 \|\chi_{5I}\,d\cdot\mathcal V_{\Gamma,s,j}g\|_2
 \lesssim_q B\|\Gamma\|_q D_q(\lambda)\|g\|_2 .
\end{equation}
To see how this estimate applies, take $\Gamma(\theta)=-\Omega(-\theta)$.
Reflection of the kernel of $S_{k,j}$ shows that the pairing of
$\sum_k Q_s S_{k,j}((\partial_k a_I)h_I)$ with $g$ equals
$\langle h_I,d_I\cdot\mathcal V_{\Gamma,s,j}g\rangle$.
Thus \eqref{eq:local-vector} gives the desired bound by duality.

We now prove \eqref{eq:local-vector}. First take $g\in C_c^\infty$.
We reduce to $j=0$ by replacing $A(x)$ by $2^{-j}A(2^jx)$,
$g(x)$ by $2^{jn/2}g(2^jx)$, $I$ by $2^{-j}I$ and $s$ by $2^{-j}s$.
This preserves $\|\nabla A\|_{\BMO}$ and $\|g\|_2$.
In these rescaled variables write $V=\mathcal V_{\Gamma,s,0}g$.

\step{Removal of fluctuations below scale $s$}
For each multi-index $\nu$, $s^{|\nu|}\partial^\nu Q_s$ is
convolution with $(\partial^\nu\psi)_s$. The kernel $\partial^\nu\psi$
is smooth, compactly supported and has integral zero. The multiplier
calculation above therefore gives, for any fixed integer $l>n/2$,
\[
 \sum_{|\nu|\le l}s^{2|\nu|}\|\partial^\nu V\|_2^2
 \lesssim_{q,l} s^{2/q'}\|\Gamma\|_q^2\|g\|_2^2.
\]
Tile $\R^n$ by cubes $K$ of side $s$. Subtracting $m_{5K}d_I$
from both $d_I$ and its mollification, we obtain
\[
 \int_K |d_I-d_{I,s}|^2
 \lesssim \int_{5K}|d_I-m_{5K}d_I|^2
 \lesssim B^2 s^n .
\]
The first inequality follows from Jensen's inequality and the
support of $\zeta_s$, and the second from John--Nirenberg.
Sobolev embedding on each rescaled cube now gives
\[
 \begin{aligned}
 \|(d_I-d_{I,s})\cdot V\|_2^2
 &\lesssim B^2\sum_K s^n\sup_K |V|^2\\
 &\lesssim B^2\sum_{|\nu|\le l}s^{2|\nu|}\|\partial^\nu V\|_2^2
 \lesssim_q B^2s^{2/q'}\|\Gamma\|_q^2\|g\|_2^2 .
 \end{aligned}
\]
Here $l$ can be fixed in terms of $n$. It remains to prove
\eqref{eq:local-vector} for $d_{I,s}$.

\step{Directional derivatives on line segments}
Put $a_s=\zeta_s*a_I$, so $\nabla a_s=d_{I,s}$, and set
\[
 \mathbf Z=\frac{\chi_{5I}d_{I,s}}{B\sqrt{L(s)}}.
\]
We claim that there are constants $C,c>0$ such that for every
unit vector $e$, every $x_0\in\R^n$, every unit interval $J$
and every $a\ge0$,
\begin{equation}\label{eq:directional}
 \int_J \chi_{\{|e\cdot \mathbf Z(x_0+te)|>a\}}
      |e\cdot \mathbf Z(x_0+te)|^2\,dt\le C\exp(-ca^2).
\end{equation}
We derive this estimate from second differences of $A$.
If the segment misses $5I$, the left-hand side vanishes.
Otherwise the segment and its $s$-neighborhood lie in $10I$. For $F(t)=a_s(x_0+te)$,
the bound for $a_I$ gives $|m_JF'|\lesssim B$.
For $x\in\R^n$ and $z\ne0$, subtract an affine function with
gradient equal to the mean of $\nabla A$ on the cube of side
$4|z|$ centered at $x$. Morrey's inequality with exponent $2n$
and John--Nirenberg bound the two resulting increments from
$x$ to $x\pm z$ by $CB|z|$. The affine terms cancel, so
\[
 |A(x+z)-2A(x)+A(x-z)|\lesssim B|z|.
\]
Convolution with $\zeta_s$ preserves this bound. Thus
$|F(t+h)-2F(t)+F(t-h)|\lesssim B|h|$. Also
$\|F''\|_\infty\lesssim B/s$ by subtracting a local mean of
$\nabla A$ in the convolution with $\partial_e\zeta_s$,
where $\partial_e=e\cdot\nabla$.

The square root of the logarithm in $D_q$ comes from summing
bounded martingale differences. Let $\mathbb E_k$ denote averaging on the $2^k$ dyadic
subintervals of $J$, and put $K=\lceil\log_2(1/s)\rceil$.
On the two halves of a parent interval $[t,t+h]$ the averages
of $F'$ differ by
\[
 \frac{2}{h}\{2F(t+h/2)-F(t)-F(t+h)\}.
\]
Consequently $X_k=(\mathbb E_{k+1}-\mathbb E_k)F'/B$ takes
opposite values $b$ and $-b$ on these halves, with $|b|\le C$
uniformly. For $u\in\R$, conditional averaging gives
\[
 \mathbb E_k\exp(uX_k)=\cosh(ub)\le\exp(C^2u^2/2),\qquad
 \int_J\exp\Big(u\sum_{k<K}X_k\Big)\,dt\le\exp(C^2Ku^2/2).
\]
The second estimate follows by conditioning successively from
level $K-1$ down to level zero, since all earlier differences
are constant on each parent. Both $m_JF'/B$ and $(F'-\mathbb E_K F')/B$ are bounded,
the latter by $C2^{-K}/s$. For $K\ge1$, exponential Chebyshev
applied with both signs and optimized in $u$ gives
\[
 |\{t\in J:|F'(t)|>a B\sqrt{L(s)}\}|\le C\exp(-ca^2).
\]
Indeed, for $a$ above a fixed constant the sum of the differences
must exceed $a\sqrt{L(s)}/2$ in modulus and $K\lesssim L(s)$.
The case $K=0$ follows directly from the two bounded terms.
Integrating this distribution bound gives \eqref{eq:directional}
after decreasing $c$ to absorb $1+a^2$.

\step{From one frequency annulus to the local estimate}
Extend $w_0(u)=\varphi(u)/u$ by zero outside $(1/4,1)$ and write
\[
 W_\theta f(x)=\int_\R w_0(u)f(x-u\theta)\,du,\qquad
 \mathcal A_\Gamma f=\int_{\Sn}\Gamma(\theta)\theta W_\theta f\,d\sigma(\theta).
\]
Then $V=\mathcal A_\Gamma Q_sg$. Let $g_0$ be the projection of
$g$ to $|\xi|<2$ and $g_H$ its projection to $H\le|\xi|<2H$
with dyadic $H\ge2$. Proposition~\ref{prop:shell} below, applied
to $Q_sg_H$ using \eqref{eq:directional}, gives
\[
 \|\mathbf Z\cdot\mathcal A_\Gamma Q_sg_H\|_2
 \lesssim_q \|\Gamma\|_q H^{-\tau}\min(1,sH)\|g_H\|_2 ,
\]
where the minimum follows from $\widehat\psi(0)=0$.
For $Y=\mathcal A_\Gamma Q_sg_0$, apply \eqref{eq:product-tail}
with $a=0$ in the coordinate directions. Its proof below uses only
\eqref{eq:directional} and the one-dimensional Sobolev inequality.
By the Fourier support of $Y$ and Young's inequality,
\[
 \|\mathbf Z\cdot Y\|_2\lesssim\sum_{i=1}^n
       (\|Y_i\|_2+\|\partial_iY_i\|_2)
 \lesssim \|\Gamma\|_1\|Q_sg_0\|_2
 \lesssim_q s\|\Gamma\|_q\|g\|_2 .
\]
Since $0<\tau<1$, the dyadic sum satisfies
\[
 s+\sum_{H\ge2} H^{-\tau}\min(1,sH)
 \le s+s\sum_{2\le H\le s^{-1}}H^{1-\tau}
        +\sum_{H>s^{-1}}H^{-\tau}
 \lesssim_q s^\tau .
\]
Multiplying by $B\sqrt{L(s)}$ proves \eqref{eq:local-vector} for
$d_{I,s}$. For fixed $s$ the localized smooth field is bounded,
so the frequency sums also converge after multiplication.
The fluctuation estimate gives the claim for $d_I$.
Rescale to the original cube and pass to general $g\in L^2$
by Fatou's lemma along an a.e.\ convergent subsequence of
the convolutions.

\step{The corrected adjoint}
By \eqref{eq:local-vector}, the preceding duality argument and
bounded overlap of the cubes $5I$,
\[
 \|Q_sT_{\Omega,A;j}h\|_2^2
 \lesssim\sum_I\|Q_sT_{\Omega,A;j}h_I\|_2^2
 \lesssim_q B^2\|\Omega\|_q^2D_q(\lambda)^2\|h\|_2^2.
\]
For the adjoint use the same cubes and put
$W_j(z)=-\Omega(-z)|z|^{-n-1}\varphi(2^{-j}|z|)$, so that
$\vec S_j$ has kernel $zW_j(z)$ and $(\vec S_j)_k=S_{k,j}^*$. Expanding gives
\[
 \widetilde T_{\Omega,A;j}h_I
 =a_I(W_j*h_I)-W_j*(a_I h_I)-d_I\cdot\vec S_jh_I .
\]
The first two terms after applying $Q_s$ have combined $L^2$ norm
at most $C_q B\|\Omega\|_q\lambda^\tau\|h_I\|_2$, by the argument
for $V_j$ with angular function $\Gamma(\theta)=-\Omega(-\theta)$.

Write $b=\nabla A$ and $b_s=\zeta_s*b$. Freezing $\vec S_jh_I$
at $x$ in the last term produces $-(Q_s b)\cdot\vec S_jh_I$,
which cancels exactly in $G_{s,j}$. Since $\int\psi_s=0$, we have
\begin{equation}\label{eq:gradient-split}
\begin{aligned}
 &-Q_s(d_I\cdot\vec S_jh_I)(x)+(Q_sb)(x)\cdot\vec S_jh_I(x)\\
 &\quad= -d_{I,s}(x)\cdot Q_s\vec S_jh_I(x)\\
 &\qquad+\int\psi_s(x-y)(b_s(x)-b(y))\cdot
             [\vec S_jh_I(y)-\vec S_jh_I(x)]\,dy .
\end{aligned}
\end{equation}
Here $d_{I,s}=b_s-b_I$ and $Q_s\vec S_jh_I=\mathcal V_{\Gamma,s,j}h_I$.
The first term on the right is controlled by \eqref{eq:local-vector}
since it is supported in $5I$. In the integral, $b_s(x)-b(y)$ is independent of $I$.
We therefore sum over $I$ before taking norms, replacing $h_I$ by
$h$, and denote the resulting integral by $H$.
On the cube of side $2s$ centered at $x$, John--Nirenberg and
the bound for $\zeta_s$ give
\[
 \int|\psi_s(x-y)|\,|b_s(x)-b(y)|^2\,dy\lesssim B^2 .
\]
Indeed, subtract the cube mean in both terms. Cauchy--Schwarz
in $y$ followed by the translation estimate above gives
\[
 \|H\|_2^2\lesssim B^2\int_{|z|\le s}|\psi_s(-z)|
  \|\vec S_jh(\cdot+z)-\vec S_jh\|_2^2\,dz
 \lesssim_q B^2\|\Omega\|_q^2\lambda^{2\tau}\|h\|_2^2 .
\]
Bounded overlap for the other terms and density prove
\eqref{eq:critical}. It remains to prove the frequency estimate used in
\eqref{eq:local-vector}.

\subsection{A vector convolution estimate on a frequency annulus}
\label{sec:shell}

We use the notation $W_\theta$ and $\mathcal A_\Gamma$ from
Section~\ref{sec:single}. The estimate below depends on $\mathbf Z$ only through the constants
in \eqref{eq:directional}.

\begin{proposition}\label{prop:shell}
Let $\mathbf Z:\R^n\to\R^n$ be Borel measurable.
Suppose that \eqref{eq:directional} holds on every unit segment
with the same constants $C,c$. Let $1<q<\infty$ and
$\Gamma\in L^q(\Sn)$. If $H\ge2$, $f\in L^2(\R^n)$ and
$\widehat f$ vanishes a.e.\ outside $H\le|\xi|<2H$, then
\begin{equation}\label{eq:shell}
 \|\mathbf Z\cdot\mathcal A_\Gamma f\|_2
 \lesssim_q H^{-1/q'}\|\Gamma\|_q\|f\|_2 .
\end{equation}
The implicit constant may also depend on $C,c$ in
\eqref{eq:directional}, the dimension and the radial cutoff.
\end{proposition}

\begin{proof}
Put $\mathbf Z_N=\mathbf Z\chi_{\{|\mathbf Z|\le N\}}$. This truncation preserves
\eqref{eq:directional} with the same constants. We suppress the
subscript $N$ until the last step. Boundedness is used only to
identify the limits of the frequency and angular sums for fixed $N$.
All estimates are uniform in $N$.

The proof separates the multiplier into components parallel and
perpendicular to the central direction of each frequency cell.
The parallel component decays faster. For the perpendicular
component we first bound sums over an arbitrary collection of
directions, then count the cells on which the multiplier is large.

\step{A directional product bound}
For a scalar or vector field $Y$ with $Y,\partial_eY\in L^2$,
\begin{equation}\label{eq:product-tail}
 \|\chi_{\{|e\cdot \mathbf Z|>a\}}(e\cdot \mathbf Z)Y\|_2
 \lesssim e^{-c_1a^2}\big(\|Y\|_2+\|\partial_eY\|_2\big)
 \qquad(a\ge0).
\end{equation}
Indeed, partition each line parallel to $e$ into unit intervals.
On each interval $J$ multiply \eqref{eq:directional} by
$\sup_J |Y|^2$ and bound this supremum by
$C\int_J(|Y|^2+|\partial_eY|^2)\,dt$ on almost every line.
Summation and integration in the transverse variable give
\eqref{eq:product-tail}. In particular, the factor in parentheses
is $O(\|Y\|_2)$ when $|\xi\cdot e|\le2$ on the Fourier support
of $Y$, by Plancherel.

\step{Rectangular partial sums}
Let $\mathcal D$ be a set of $M\ge1$ unit vectors. Suppose
that $Y_\nu$, $\nu\in\mathcal D$, are pairwise orthogonal in
$L^2(\R^n;\mathbb C^n)$. Put
\[
 \mathfrak M Y(x)=
 \sup_{\mathcal R}\left|\sum_{\nu\in\mathcal D\cap\mathcal R}Y_\nu(x)\right|,
 \qquad E_Y=\left(\sum_\nu\|Y_\nu\|_2^2\right)^{1/2},
\]
where $\mathcal R$ ranges over axis-parallel rectangles in
$\R^n$ with any choice of endpoints. Only finitely many subsets
occur. We claim that
\begin{equation}\label{eq:rectangles}
 \|\mathfrak M Y\|_2\lesssim_n(1+\log M)^n E_Y .
\end{equation}
We use the standard dyadic proof of the Rademacher--Menshov
inequality in each coordinate. Give equal coordinates the same rank. Embed each
rank set in $\{1,\ldots,2^k\}$,
where $k=\lceil\log_2 M\rceil$. An interval of ranks is a
disjoint union of at most $2(k+1)$ dyadic intervals, since at
most two maximal intervals of each length are needed. Thus each
rectangle selects a disjoint union of at most $C_n(k+1)^n$
dyadic rectangles in rank space. Write $Y_D$ for the sum
selected by such a dyadic rectangle $D$. Cauchy--Schwarz gives
\[
 (\mathfrak M Y)^2\le C_n(k+1)^n\sum_D|Y_D|^2 .
\]
For each choice of the $n$ side lengths the rectangles
partition the rank grid. By orthogonality,
$\sum_D\|Y_D\|_2^2=(k+1)^n E_Y^2$, proving \eqref{eq:rectangles}.

For $C(b,h)=\{\nu:|\nu-b|_\infty\le h\}$ and each coordinate
$i$, we also have the pointwise estimate
\[
 \left|\sum_{\nu\in\mathcal D\cap C(b,h)}
       (b_i-\nu_i)(Y_\nu)_i(x)\right|
 \le 2h\,\mathfrak M Y(x).
\]
Indeed, inside this cube write
\[
 b_i-\nu_i=\int_0^h
 \big(\chi_{\{\nu_i<b_i-t\}}-\chi_{\{\nu_i>b_i+t\}}\big)\,dt .
\]
Each half-space cuts the cube in a rectangle. The resulting
bound holds even when $b$ and $h$ depend on $x$.

\step{Tangential fields}
Let $P_{\nu^\perp}$ denote orthogonal projection onto $\nu^\perp$.
Assume in addition that
\[
 \nu\cdot Y_\nu=0,\qquad
 \operatorname{supp}\widehat Y_\nu
       \subset\{\xi:|P_{\nu^\perp}\xi|\le2\}.
\]
With $p_*=n+1/2$ we have
\begin{equation}\label{eq:tangential}
 \left\| \mathbf Z\cdot\sum_{\nu\in\mathcal D}Y_\nu\right\|_2
 \lesssim [\log(2+M)]^{p_*} E_Y .
\end{equation}
To prove this, fix $A_0\ge1$. At points with $r=|\mathbf Z(x)|\le
4\sqrt n A_0$ the sum after multiplication is bounded by
$4\sqrt n A_0\mathfrak M Y(x)$. At the other points let
$e=\mathbf Z(x)/r$ and $h=2A_0/r$. The cubes $C(e,h)$ and $C(-e,h)$
are disjoint since $|e|_\infty\ge1/\sqrt n$. For either
$b=e$ or $b=-e$, tangency and the coordinate estimate give
\[
 \left|\mathbf Z\cdot\sum_{\nu\in\mathcal D\cap C(b,h)}Y_\nu\right|
 = r\left|\sum_{\nu\in\mathcal D\cap C(b,h)}(b-\nu)\cdot Y_\nu\right|
 \le 2nrh\,\mathfrak M Y(x).
\]
Thus the factor $r$ is canceled by the width of the cubes.

For each remaining $\nu$ we have
\[
 |P_{\nu^\perp} \mathbf Z|=r\sqrt{1-|\nu\cdot e|^2}
 \ge \frac r{\sqrt2}\min\{|\nu-e|,|\nu+e|\}> A_0 .
\]
For each $\nu$ fix an orthonormal basis
$e_1^\nu,\ldots,e_{n-1}^\nu$ of $\nu^\perp$ independently of $x$.
Where $|P_{\nu^\perp}\mathbf Z|>A_0$, the largest
$|e_i^\nu\cdot \mathbf Z|$ is at least
$|P_{\nu^\perp}\mathbf Z|/\sqrt{n-1}>A_0/\sqrt{n-1}$. Therefore
\[
 \chi_{\{|P_{\nu^\perp}\mathbf Z|>A_0\}}|\mathbf Z\cdot Y_\nu|
 \le\sqrt{n-1}\sum_{i=1}^{n-1}
 \chi_{\{|e_i^\nu\cdot \mathbf Z|>A_0/\sqrt{n-1}\}}
 |e_i^\nu\cdot \mathbf Z|\,|Y_\nu|.
\]
The Fourier support condition bounds
every $\|\partial_{e_i^\nu}Y_\nu\|_2$ by $4\pi\|Y_\nu\|_2$.
Thus \eqref{eq:product-tail} in these fixed directions gives
\[
 \|\chi_{\{|P_{\nu^\perp}\mathbf Z|>A_0\}}\mathbf Z\cdot Y_\nu\|_2
 \lesssim e^{-c_2A_0^2}\|Y_\nu\|_2.
\]
Outside the two cubes use $\sum_\nu\|Y_\nu\|_2\le\sqrt M E_Y$.
Inside them use \eqref{eq:rectangles}. Together these bounds give
\[
 \left\| \mathbf Z\cdot\sum_\nu Y_\nu\right\|_2
 \lesssim\big(A_0(1+\log M)^n+\sqrt M e^{-c_2A_0^2}\big)E_Y .
\]
Taking $A_0=C_0\sqrt{\log(2+M)}$ with $C_0$ sufficiently large
proves \eqref{eq:tangential}. In particular, orthogonality was
used only before multiplication by the spatially varying field.

\step{Counting directions with a large multiplier}
First assume $|\Gamma|\le\chi_E$ for a measurable $E\subset\Sn$.
Set $\mu=\sigma(E)$ and $T=1+H\mu$. For $H\le|\xi|<2H$ write
$\omega=\xi/|\xi|$. The multiplier satisfies
\[
 \begin{aligned}
 m_\Gamma(\xi)
   &=\int_{\Sn}\Gamma(\theta)\theta
                 \widehat w_0(\xi\cdot\theta)\,d\sigma(\theta),\\
 |m_\Gamma(\xi)|
   &\lesssim\int_E(1+H|\omega\cdot\theta|)^{-2}\,d\sigma(\theta)
     \lesssim H^{-1}.
 \end{aligned}
\]
This follows from rapid decay of $\widehat w_0$ and the equatorial
integral in Section~\ref{sec:single}. Fix $C_*$ with $|m_\Gamma|\le C_*/H$.
Assign each $\omega$ to its nearest point $\nu$ in a maximal
$H^{-1}$-separated set on $\Sn$, resolving ties in a fixed order.
Then $|\omega-\nu|\le H^{-1}$.

For $0<\varepsilon\le1$ call a cell active if it contains
the direction of some $\xi$ in the annulus for which
$|m_\Gamma(\xi)|\ge C_*\varepsilon/(2H)$. Let $M$ be the number
of active cells. We may assume $M\ge1$. With $r=C_1/(\varepsilon H)$ and $C_1$ a
sufficiently large fixed constant, each active center satisfies
\begin{equation}\label{eq:belt}
 S_\nu=\{\theta\in\Sn:|\theta\cdot\nu|\le r\},\qquad
 \sigma(E\cap S_\nu)\ge c_3\varepsilon/H .
\end{equation}
Indeed, for a frequency witnessing activity and $\theta\notin S_\nu$,
we have $|\theta\cdot\omega|\ge r-1/H\ge r/2$ when $C_1\ge2$. If $r<1$,
its contribution in modulus is at most
\[
 C\left(\int_{r/2}^{1/2}(1+Ht)^{-2}\,dt+H^{-2}\right)
 \le \frac{C'}{H^2r}=\frac{C'\varepsilon}{C_1H}.
\]
For $r\ge1$ there is no outside contribution. Take $C_1$ so
that this error is at most $C_*\varepsilon/(4H)$, and use
$\|\widehat w_0\|_\infty$ on the remaining band.

Since $M$ enters \eqref{eq:tangential} only logarithmically,
the following polynomial bound suffices.
\begin{equation}\label{eq:count}
 M\lesssim_n (T/\varepsilon)^{4n}.
\end{equation}
To see this, measure separation modulo sign by
$\operatorname{dist}_{\pm}(\nu,\nu')=\min\{|\nu-\nu'|,|\nu+\nu'|\}$.
If $\operatorname{dist}_{\pm}(\nu,\nu')\ge\Delta$ and $r\le c_n\Delta$ for a small
enough $c_n$, then
\[
 \sigma(S_\nu\cap S_{\nu'})\lesssim_n r^2/\Delta .
\]
Indeed, reverse one sign if necessary so that the angle
$\phi$ lies in $(0,\pi/2]$. Then $\sin\phi\gtrsim\Delta$.
In suitable coordinates on the plane of the two normals the
projection of the intersection lies in the parallelogram
\[
 |t_1|\le r,\qquad |t_1\cos\phi+t_2\sin\phi|\le r .
\]
Its area is $4r^2/\sin\phi$, and it lies in the disk of radius
$1/2$ by the choice of $c_n$. For $n\ge3$ the density of the
projected surface measure is a constant times
$(1-|t|^2)^{(n-4)/2}$, bounded on this disk. For $n=2$ the
parallelogram misses the unit circle.

With $C_1$ and $c_3$ now fixed, put
$\Delta=C_2 T\varepsilon^{-4}/H$, choosing $C_2$ large enough
for the separation and absorption below. If $\Delta\ge1$, the total
number of cells is $O(H^{n-1})$, which gives \eqref{eq:count}.
Otherwise $r/\Delta=C_1\varepsilon^3/(C_2T)\le c_n$. Choose
a maximal $\Delta$-separated subfamily of the active centers
for $\operatorname{dist}_{\pm}$ and let $P$ be its cardinality. By
\eqref{eq:belt} and Cauchy--Schwarz on $E$, with sums over
this subfamily,
\[
 \left(\frac{c_3P\varepsilon}H\right)^2
 \le \left(\int_E\sum_\nu\chi_{S_\nu}\,d\sigma\right)^2
 \le\mu\int_{\Sn}\left(\sum_\nu\chi_{S_\nu}\right)^2d\sigma
 \lesssim_n\mu(Pr+P^2r^2/\Delta).
\]
After multiplication by $H^2$, the quadratic term on the
right is at most
$C_n C_1^2(H\mu/T)P^2\varepsilon^2/C_2$. Since $H\mu/T\le1$, we choose $C_2$ so that this is at most
$c_3^2 P^2\varepsilon^2/2$ and absorb it on the left. The linear term gives
$P\lesssim H\mu\,\varepsilon^{-3}\le T\varepsilon^{-3}$.
Every active center is within $\Delta$ of a selected center
or its negative. Disjoint caps of radius $1/(3H)$ about the
fine centers show that each such neighborhood contains
$O_n((1+H\Delta)^{n-1})$ centers. Hence
\[
 M\lesssim T\varepsilon^{-3}(1+H\Delta)^{n-1}
 \lesssim (T/\varepsilon)^{4n}.
\]

\step{A bound for a kernel supported on $E$}
We show that for $|\Gamma|\le\chi_E$,
\begin{equation}\label{eq:bounded-piece}
 \|\mathbf Z\cdot\mathcal A_\Gamma f\|_2
 \lesssim H^{-1}(1+\log T)^{p_*}\|f\|_2 .
\end{equation}
The component parallel to the frequency has an extra power
of decay. Indeed,
\[
 |\omega\cdot m_\Gamma(\xi)|
 \lesssim\int_{\Sn}|\omega\cdot\theta|
         (1+H|\omega\cdot\theta|)^{-3}\,d\sigma(\theta)
 \lesssim H^{-2}.
\]
For the last bound substitute $v=H|\omega\cdot\theta|$ near the
equator and use $O(H^{-3})$ away from it. Since
$|\nu-\omega|\le H^{-1}$ and $|m_\Gamma|\le C_*/H$, we also
have $|\nu\cdot m_\Gamma|\lesssim H^{-2}$ in the cell of $\nu$.
Define $Y^\parallel$ on the whole annulus by
$\widehat{Y^\parallel}(\xi)=\nu(\nu\cdot m_\Gamma(\xi))\widehat f(\xi)$
in the cell of $\nu$, with zero extension off the annulus.
Plancherel gives $\|Y^\parallel\|_2\lesssim H^{-2}\|f\|_2$.
Apply \eqref{eq:product-tail} with $a=0$ and $e=e_i$ to
the $i$th component. Since $|\xi_i|\le2H$ on its Fourier support,
\[
 \begin{aligned}
 \|\mathbf Z\cdot Y^\parallel\|_2
 &\lesssim\sum_{i=1}^n
       \big(\|Y_i^\parallel\|_2+\|\partial_i Y_i^\parallel\|_2\big)\\
 &\lesssim (1+H)H^{-2}\|f\|_2\lesssim H^{-1}\|f\|_2 .
 \end{aligned}
\]
Here $\partial_i$ acts in physical space, so the discontinuities
of the frequency partition cause no loss.

For the tangential part, set $\varepsilon=2^{-k}$ for $k=0,1,\ldots$ and let
\[
 \Xi_k=\{\xi:H\le|\xi|<2H,\quad
      C_*\varepsilon/(2H)<|m_\Gamma(\xi)|\le C_*\varepsilon/H\}.
\]
On this level define
\[
 \widehat Y_\nu(\xi)=
 \chi_{\Xi_k}(\xi)\chi_{\{\omega\text{ in the cell of }\nu\}}
      P_{\nu^\perp}m_\Gamma(\xi)\widehat f(\xi).
\]
These fields are tangential and have disjoint frequency sets
up to null sets. Moreover $|P_{\nu^\perp}\xi|\le
|\xi||\omega-\nu|\le2$, and
\[
 \left(\sum_\nu\|Y_\nu\|_2^2\right)^{1/2}
 \le C_*2^{-k}H^{-1}\|f\|_2 .
\]
Every participating cell is active at level $\varepsilon$.
Hence \eqref{eq:count} gives $\log(2+M)\lesssim_n 1+\log T+k$.
Applying \eqref{eq:tangential} on this level and summing gives
\[
 \frac{C\|f\|_2}{H}
 \sum_{k\ge0}2^{-k}(1+\log T+k)^{p_*}
 \lesssim\frac{\|f\|_2}{H}(1+\log T)^{p_*}.
\]
The levels exhaust the nonzero multiplier. Their partial sums
converge in $L^2$ by orthogonality, hence also after multiplication
by the fixed bounded field. This proves \eqref{eq:bounded-piece}.

\step{Summation over angular levels}
Assume $\|\Gamma\|_q=1$ by homogeneity. For
$\Gamma_>=\Gamma\chi_{\{|\Gamma|>H^{1/q}\}}$ we have
$\|\Gamma_>\|_1\le H^{-1/q'}$. The identity
\[
 \partial_\theta W_\theta f(x)
       =\int w_0'(u)f(x-u\theta)\,du
\]
holds by integration by parts, first on test functions and
then in distributions. Here $\partial_\theta=\theta\cdot\nabla_x$.
Thus $\|W_\theta f\|_2+
\|\partial_\theta W_\theta f\|_2\lesssim\|f\|_2$. Using
\eqref{eq:product-tail} at $a=0$ and Minkowski's inequality,
\[
 \|\mathbf Z\cdot\mathcal A_{\Gamma_>}f\|_2
 \le\int_{\Sn}|\Gamma_>(\theta)|
       \|(\theta\cdot \mathbf Z)W_\theta f\|_2\,d\sigma(\theta)
 \lesssim H^{-1/q'}\|f\|_2 .
\]
For the remaining levels take $b_\ell=2^{-\ell}H^{1/q}$,
$F_\ell^\Gamma=\{b_\ell/2<|\Gamma|\le b_\ell\}$, $\ell\ge0$.
Chebyshev gives $H\sigma(F_\ell^\Gamma)\le 2^{q(\ell+1)}$. In particular,
\[
 1+\log(1+H\sigma(F_\ell^\Gamma))\lesssim_q 1+\ell.
\]
Apply \eqref{eq:bounded-piece} to $\Gamma\chi_{F_\ell^\Gamma}/b_\ell$
and sum after restoring $b_\ell$. The resulting bound is
\[
 C_q H^{1/q-1}\|f\|_2\sum_{\ell\ge0}2^{-\ell}(1+\ell)^{p_*}
 \lesssim_q H^{-1/q'}\|f\|_2 .
\]
The angular series converges in $L^1(\Sn)$, so Young's inequality
identifies the $L^2$ limit after multiplication by $\mathbf Z_N$ for fixed $N$.
Finally $|\mathbf Z_N\cdot\mathcal A_\Gamma f|^2
\uparrow |\mathbf Z\cdot\mathcal A_\Gamma f|^2$ a.e., and monotone
convergence gives \eqref{eq:shell}.
\end{proof}

\subsection{Testing estimates for the short annuli}\label{sec:testing}
We collect the estimates used when the annular radius is smaller
than the intermediate scale in Section~4.

\begin{lemma}\label{lm:test}
Let $\Omega\in L^q(\Sn)$, $1<q<\infty$, satisfy \eqref{eq:1.1}.
Write $\mathcal T_j=T_{\Omega,A;j}$ or $\mathcal T_j=\widetilde T_{\Omega,A;j}$ and
$\mathcal T^{N,M}=\sum_{j=N}^M \mathcal T_j$. Uniformly in $N,M$,
\begin{align}
 |\langle\varphi_1,\mathcal T^{N,M}\varphi_2\rangle|
 &\lesssim B\|\Omega\|_1 r^n d_1d_2,\label{eq:weak-testing}\\
 \|\mathcal T^{N,M}1\|_{\BMO}&\lesssim_q B\|\Omega\|_q,\label{eq:test}\\
 \|Q_s\mathcal T_j1\|_\infty&\lesssim B\|\Omega\|_1(s/2^j)^{1/2}
                   \qquad(0<s\le2^j).\label{eq:constant-decay}
\end{align}
Here $\varphi_i\in C_c^\infty(B(x_0,r))$ and
$d_i=\|\varphi_i\|_\infty+r\|\nabla\varphi_i\|_\infty$.
\end{lemma}

\begin{proof}
Finite annular kernels are locally integrable in $(x,y)$
by H\"older on compact annuli and $\nabla A\in L^{q'}_{\rm loc}$.
For \eqref{eq:weak-testing} it suffices to consider the original operator.
For real test functions put $F_h(y)=\varphi_1(y+h)\varphi_2(y)$.
Only $|h|\le2r$ contributes. On the cube $I$ of side $8r$ centered at
$x_0$, integration along segments and a change of variables give
\[
 \int R_A(y+h,y)F_h(y)\,dy
 =\int_0^1\int_I \nabla A_I(y)\cdot h
      [F_h(y-th)-F_h(y)]\,dy\,dt .
\]
The difference is supported in $I$ and has integral zero, which
justifies subtracting the mean gradient. Its supremum is at most
$|h|d_1d_2/r$. Thus the last integral is bounded in modulus by
$C B r^{n-1}d_1d_2|h|^2$. Integrating in $h$ against the absolute
annular kernel leaves the radial factor $r^{-1}\int_0^{2r}d\rho=2$,
proving \eqref{eq:weak-testing}.

\step{Radial identities}
Write
\[
 \delta_{r,\theta}A(x)=\frac{A(x)-A(x-r\theta)}r
       =\int_0^1\nabla A(x-tr\theta)\cdot\theta\,dt .
\]
For almost every $(x,\theta)$ this is locally absolutely continuous
in $r>0$ and $-\partial_r \delta_{r,\theta}A(x)=r^{-2}R_A(x,x-r\theta)$.
Integration by parts for the operator and \eqref{eq:1.1} for its
adjoint give
\begin{align*}
 \TN 1(x)&=\int_{\Sn}\Omega(\theta)\int_0^\infty
          \Phi_{N,M}'(r)\delta_{r,\theta}A(x)\,dr\,d\sigma(\theta),\\
 \widetilde T_{\Omega,A;j}1(x)&=-\int_{\Sn}\Omega(-\theta)\int_0^\infty
    \varphi(2^{-j}r)\delta_{r,\theta}A(x)\,\frac{dr}{r}\,d\sigma(\theta).
\end{align*}
The identities hold in $L^1_{\rm loc}$ by Fubini and the segment
formula. Translation invariance of BMO and $\|\Phi_{N,M}'\|_1\lesssim1$
give \eqref{eq:test} for $\TN$.

To compare the two difference quotients at $x$ and $y$, suppose
$r\asymp 2^j$ and $|x-y|\lesssim_n 2^j$. Subtract the same affine
function at all four points. Its contribution cancels. Morrey's inequality from
Section~2 on a cube of side $C_n 2^j$, with exponent $2n$, gives
\[
 |\delta_{r,\theta}A(x)-\delta_{r,\theta}A(y)|
 \lesssim B(2^{-j}|x-y|)^{1/2}.
\]
For a single annulus both radial measures have uniformly bounded total variation,
so cancellation of $\psi_s$ proves \eqref{eq:constant-decay}.

\step{The adjoint test}
Fix a cube $I$ of side $l$. For $2^j>l$, the preceding difference
estimate bounds the oscillation of the adjoint sum on $I$ by
$CB\|\Omega\|_1\sum_{2^j>l}(l/2^j)^{1/2}$. For $2^j\le l$ the
segments from $I$ stay in $3I$. In the segment formula replace
$\nabla A$ by $b=(\nabla A-m_{3I}\nabla A)\chi_{3I}$ using
\eqref{eq:1.1}. For fixed $0<t\le1$ the resulting vector
convolution has multiplier
\[
 -\int_{\Sn}\theta\,\Omega(-\theta)\int_{1/4}^1
        \varphi(u)e^{-2\pi i 2^jtu\theta\cdot\xi}\,\frac{du}u\,d\sigma(\theta).
\]
By cancellation and Section~\ref{sec:single}, its modulus is at most
$C_q\|\Omega\|_q\min\{2^jt|\xi|,(2^jt|\xi|)^{-1/q'}\}$ for $\xi\ne0$.
This bound sums geometrically in $j$, uniformly in $t,\xi$.
At $\xi=0$ the multiplier vanishes.
By Plancherel and integration in $t$, the near sum has $L^2(I)$
norm at most $C_q\|\Omega\|_q\|b\|_2\lesssim_q B\|\Omega\|_q |I|^{1/2}$.
This proves \eqref{eq:test}.
\end{proof}

\subsection{Two estimates used in the weighted argument}

The following convolution occurs when we sum the gradient term
separated from the adjoint. In \eqref{eq:conv} and \eqref{eq:bases},
the two lines give separate estimates, one unweighted with an $L^a$
kernel and one weighted with a bounded kernel.

\begin{lemma}\label{lm:conv}
Let $\omega$ be integrable with mean zero on $\Sn$. Set $\omega(z)=\omega(z/|z|)$
for $z\ne0$ and define
\[
 C_\omega^{N,M}h(x)=\int_{\R^n}
       \frac{\omega(z)}{|z|^n}\Phi_{N,M}(|z|)h(x-z)\,dz .
\]
For $1<d<\infty$ we have, uniformly in $N,M$,
\begin{equation}\label{eq:conv}
 \|C_\omega^{N,M}h\|_{L^d(U)}\lesssim C_\omega\|h\|_{L^d(U)},\qquad
 C_\omega=\begin{cases}
 \|\omega\|_a,& U=1,\quad 1<a<\infty,\\
 \|\omega\|_\infty,& U\in A_d.
 \end{cases}
\end{equation}
\end{lemma}

\begin{proof}
First let $d>b'$, $U\in A_{d/b'}$ and $\omega\in L^a$, where
$1<b<a\le\infty$. The full principal value convolution is
bounded on $L^d(U)$ with norm $O(\|\omega\|_a)$ by
\cite[Corollary~A.1, (1-4)]{CondeEtAl2017}. Indeed, for
$\|\omega\|_a=1$ the angular quantity
$b\int_0^\infty\log(e+t)\sigma\{|\omega|>t\}^{1/b}\,dt$
is bounded since $a>b$. Rescaling by a fixed constant makes it
at most one.

For the kernel with cutoff $L_J$, partition space into cubes $I$
of side $2^J$. On $I$ apply the full convolution to $h\zeta_I$,
where $\zeta_I$ is a smooth cutoff equal to one on $3I$ and
supported in $5I$. The error integrates only over $2^{J-1}\le |x-y|\le C_n 2^J$ and is bounded by
$C\|\omega\|_b \mathsf M_{b'}h(x)$ by H\"older. Sum the $d$th powers
using bounded overlap and $U\in A_{d/b'}$. Subtracting the two
cutoffs $L_M,L_{N-1}$ gives the same uniform bound for
$C_\omega^{N,M}$.

For $a=\infty$ and $U\in A_d$, openness~\cite{HPR2012} permits
a sufficiently large finite $b$. For $U=1$ and $1<a<\infty$,
fix $1<b<a$ and $D>\max(d,d',b')$. The preceding bound at $D$
also applies to the reflected angular function, hence by duality
gives the estimate at $D'$. Interpolation proves \eqref{eq:conv}.
\end{proof}

\begin{lemma}[Interpolation in the angular variable]\label{lm:transfer}
Let $F_\Lambda f$ be linear in $f$ and in the real angular
function $\Lambda$ separately. We allow either all angular functions
or only those satisfying \eqref{eq:1.1}. For every $1<d<\infty$,
assume the first bound below for each $1<a<\infty$ and the second
uniformly over weights with bounded $A_d$ characteristic.
\begin{equation}\label{eq:bases}
 \|F_\Lambda f\|_{L^d(U)}\lesssim B C_\Lambda\|f\|_{L^d(U)},\qquad
 C_\Lambda=\begin{cases}
  \|\Lambda\|_a,&U=1,\\
  \|\Lambda\|_\infty,& U\in A_d .
 \end{cases}
\end{equation}
Let $1<p,q<\infty$, $w\in A_p$ and $v=w^{1-p'}$.
If \eqref{eq:RHpair} holds for some finite $h,k>1$ and
$\Omega\in L^{q,\infty}(\Sn)$ satisfies the same moment requirement, then
\[
 \|F_\Omega f\|_{\Lpw}\lesssim B\|\Omega\|_{q,\infty}\|f\|_{\Lpw}.
\]
The conclusion is uniform for families satisfying \eqref{eq:bases}
with common constants. Both weight ranges of Theorem~\ref{thm:1.1}
satisfy \eqref{eq:RHpair}.
\end{lemma}

\begin{proof}
We choose the weighted interpolation space so that its weight is
$w^h$ and its dual weight is $v^k$. Set
\[
 \eta=\frac1{ph}+\frac1{p'k}<\frac1{q'},\qquad
 r=\eta ph=1+(p-1)h/k,\qquad U=w^h,\qquad
 \frac1{d_0}=\frac{1-1/h}{p(1-\eta)} .
\]
Then $U^{1-r'}=v^k$ and
\[
 (m_I w^h)(m_I v^k)^{r-1}\lesssim
 [(m_I w)(m_I v)^{p-1}]^h ,
\]
so $U\in A_r$. Also $1/d_0'=(1-1/k)/(p'(1-\eta))>0$, and
\[
 1/p=(1-\eta)/d_0+\eta/r,\qquad U^{\eta p/r}=w.
\]
The strict inequality in \eqref{eq:RHpair} gives
$1/(1-\eta)<q$. Choose $1/(1-\eta)<q_0<q$ and $1<a<(1-\eta)q_0$.
With $b=\|\Omega\|_{q_0}>0$, split $\Omega=\sum_{\ell\ge0}\Omega_\ell$
at the levels $|\Omega|\le b$ and
$2^{\ell-1}b<|\Omega|\le2^\ell b$ for $\ell\ge1$.
If moments are required, take $\Lambda_\ell=(I-\mathcal P)\Omega_\ell$,
where
\[
 \mathcal P g(\theta)=\frac{n}{|\Sn|}\,\theta\cdot
           \int_{\Sn}\xi g(\xi)\,d\sigma(\xi).
\]
Otherwise take $\Lambda_\ell=\Omega_\ell$. In the first case
$\int_{\Sn}\theta_i\theta_j\,d\sigma=|\Sn|\delta_{ij}/n$
shows that each $\Lambda_\ell$ satisfies \eqref{eq:1.1} and
$\mathcal P\Omega=0$. The projection is bounded on $L^a$ and
$L^\infty$. Since $\sigma\{\Omega_\ell\ne0\}\le2^{-(\ell-1)q_0}$
for $\ell\ge1$, in both cases we obtain
\[
 \|\Lambda_\ell\|_a\lesssim b\,2^{\ell(1-q_0/a)},\qquad
 \|\Lambda_\ell\|_\infty\lesssim b\,2^\ell .
\]
Interpolate \eqref{eq:bases} at $(d_0,1)$ and $(r,U)$ by
Stein--Weiss~\cite{SteinWeiss1958}. We obtain
\[
 \|F_{\Lambda_\ell} f\|_{\Lpw}
 \lesssim B\|\Lambda_\ell\|_a^{1-\eta}\|\Lambda_\ell\|_\infty^\eta
      \|f\|_{\Lpw}
 \lesssim B b\,2^{-\ell((1-\eta)q_0/a-1)}\|f\|_{\Lpw}.
\]
The exponent $(1-\eta)q_0/a-1$ is positive. For test inputs the
sum agrees with $F_\Omega f$ by the unweighted bound and convergence
of the angular series in $L^a$. Since the sphere has finite measure
and $q_0<q$, we have $b\lesssim\|\Omega\|_{q,\infty}$. Density
gives the claim.

\step{The two weight ranges}
For $p\ge q'$ and $w\in A_{p/q'}$, choose a finite $h>1$ with
$w\in RH_h$. If $p>q'$, take $k=(p-1)/(p/q'-1)$. Then
\[
 (m_I v^k)^{1/k}\lesssim (m_I w)^{-1/(p-1)}\le m_I v,
 \qquad \eta<1/p+(p/q'-1)/p=1/q'.
\]
At $p=q'$, $w\in A_1$ gives
$\operatorname{ess\,sup}_I v\lesssim m_I v$.
Choose $k$ finite and large enough that $1/(p'k)<(1-1/h)/p$.
Interchanging $(p,w,h)$ and $(p',v,k)$ proves the assertion in
case~{\rm(ii)}, including $p=q$ with $v\in A_1$. This duality concerns only the weights.
The choices are uniform for bounded weight characteristics.
\end{proof}

\section{Proof of Theorem 1.1}\label{sec:full}

We first sum the annuli for each of the two estimates in
\eqref{eq:bases}. Only after obtaining bounds uniform in $N,M$
do we apply Lemma~\ref{lm:transfer} to $F_\Omega=\TN$.
This order of summation avoids an endpoint estimate for the
maximal function $\mathsf M_{q'}$.
For the unweighted estimate take $w=1$ and $C_\Omega=\|\Omega\|_a$
with $1<a<\infty$. For the weighted estimate take $w\in A_p$ and
$C_\Omega=\|\Omega\|_\infty$. In both cases $v=w^{1-p'}\in A_{p'}$
and we assume \eqref{eq:1.1}.

\subsection{Reduction to the two scale regions}\label{sec:original}

Take real test functions $f,g$. For $0<\epsilon_1,\epsilon_2<1$ set
$\mathcal D=[\epsilon_2,\epsilon_2^{-1}]\times
[\epsilon_1,\epsilon_1^{-1}]$ and $d\nu(s,t)=ds\,dt/(st)$.
Consider the bilinear form
\begin{equation}\label{eq:bilinear-form}
 \mathcal B(f,g)=\iint_{\mathcal D}
 \langle Q_s\TN Q_t^2 f,Q_s g\rangle\dnu.
\end{equation}
On $s>t$ we use the self-adjointness of $Q_s$ and $Q_t$ to write
\[
 \langle Q_s\TN Q_t^2 f,Q_s g\rangle
 =\langle Q_t\Ta Q_s^2g,Q_t f\rangle .
\]
On this region interchange $s$ and $t$, along with $\epsilon_1$
and $\epsilon_2$. In each integral let $\mathcal D_\le$ denote the
part of the resulting rectangle where $s\le t$. The diagonal has
measure zero, so both integrals have the form
\[
 \iint_{\mathcal D_\le}\langle Q_s\mathcal T^{N,M}Q_t^2 F,Q_s H\rangle\dnu,
 \qquad
 (\mathcal T_j,F,H,P,W)=
 \begin{cases}
 (T_{\Omega,A;j}, f,g,p,w),\\
 (\widetilde T_{\Omega,A;j}, g,f,p',v).
 \end{cases}
\]
Here $\mathcal T^{N,M}=\sum_{j=N}^M\mathcal T_j$ and $W_*=W^{1-P'}$. The desired bound is
$C B C_\Omega\|F\|_{L^P(W)}\|H\|_{L^{P'}(W_*)}$ in both cases.

Choose $(n+1)/(n+2)<\theta<1$ and put $d=s^\theta t^{1-\theta}$.
Let $\mathcal T_{<d}$ and $\mathcal T_{\ge d}$ be the sums over $N\le j\le M$
with $2^j<d$ and $2^j\ge d$, respectively. On the long annuli set
\[
 \mathcal L_{s,j}=
 \begin{cases}
 Q_sT_{\Omega,A;j}&\text{for the original operator},\\
 G_{s,j}&\text{for the adjoint}.
 \end{cases}
\]
In the second case we restore the term
$-(Q_s\nabla A)\cdot\vec S_j$ after summation.

\subsection{The long annuli}\label{sec:long}

Let $I_{j,k}=[2^{j-k},2^{j-k+1})$. For fixed integers $k_1,k_2$, put
\[
 \mathcal E_j=\mathcal D_\le\cap\{d\le2^j\}
          \cap(I_{j,k_2}\times I_{j,k_1}).
\]
For each $j$, varying $(k_1,k_2)$ partitions the region $d\le2^j$
in $\mathcal D_\le$.
Since $s\le t$, $s\le 2^j$ and
$2^{j-\theta k_2-(1-\theta)k_1}\le d\le2^j$, only
\begin{equation}\label{eq:multiplicity}
 k_2\ge1,\qquad -\theta k_2/(1-\theta)\le k_1\le k_2
\end{equation}
occur up to null sets. Let $\mathcal H=\bigoplus_{j=N}^M L^2(\mathcal E_j,d\nu)$
and consider the linear map
\[
 \mathcal U F=\{\mathcal L_{s,j} Q_t^2 F\}_{j,(s,t)\in \mathcal E_j}.
\]
For fixed $k_2$ the intervals $I_{j,k_2}$ are disjoint in $j$.
At each $s$, the admissible $t$-interval has logarithmic length
at most $\log 2$. Thus
\[
 \|\{Q_sH\}\|_{L^{P'}(W_*;\mathcal H)}
 \lesssim \|H\|_{L^{P'}(W_*)}
\]
by the weighted square function inequality. We prove, for some
$\delta>0$ independent of $k_1,k_2$ and all cutoffs, that
\begin{equation}\label{eq:block}
 \|\mathcal U F\|_{L^P(W;\mathcal H)}
 \lesssim B C_\Omega 2^{-\delta k_2}\|F\|_{L^P(W)} .
\end{equation}

\step{The family bound}
For $t\in\bigcup_{j=N}^M I_{j,k_1}$ let $j_t$ be the unique index with
$t\in I_{j_t,k_1}$. Write $L_t^2$ for the norm over this union with
measure $dt/t$. We first estimate the original family.
Take the cube $I$ centered at $x$ with side length $2^{j+2}$.
By \eqref{eq:affine} and the local estimates in Section~2,
\[
 \left(2^{-jn}\int_{|x-y|<2^j}|2^{-j}R_A(x,y)|^h\,dy\right)^{1/h}
 \lesssim_h B,\qquad 1<h<\infty .
\]
Applying H\"older on the annulus with $h=\alpha'$ gives, for
$1<\alpha<\min(2,P)$,
\begin{equation}\label{eq:annular-majorant}
\begin{aligned}
 |T_{\Omega,A;j}u(x)|
 &\lesssim B\left(2^{-jn}\int_{|x-y|<2^j}
             |\Omega(x-y)u(y)|^\alpha\,dy\right)^{1/\alpha}\\
 &\lesssim B\left(\int_{\Sn}|\Omega(\omega)|^\alpha
             \mathsf M_\omega(|u|^\alpha)(x)\,d\sigma(\omega)\right)^{1/\alpha},
\end{aligned}
\end{equation}
where $\mathsf M_\omega f(x)=\sup_{r>0}(2r)^{-1}\int_{-r}^r
|f(x-t\omega)|\,dt$ is the directional maximal function. The same argument applies at any radius
$R>0$ to the integral of the absolute kernel over $R/4<|x-y|\le R$.

When $W=1$ take $\alpha<a$. Minkowski in
$L^{P/\alpha}_x(L_t^{2/\alpha})$ and the one-dimensional
Fefferman--Stein inequality~\cite{FeffermanStein1971} on lines
parallel to $\omega$ give
\[
 \|T_{\Omega,A;j_t}u_t\|_{L^P(L_t^2)}^\alpha
 \lesssim B^\alpha\int_{\Sn}|\Omega(\omega)|^\alpha
       \|\mathsf M_\omega(|u_t|^\alpha)\|_{L^{P/\alpha}(L_t^{2/\alpha})}\,d\sigma
 \lesssim (B\|\Omega\|_a\|u_t\|_{L^P(L_t^2)})^\alpha .
\]
For bounded $\Omega$ choose $\alpha$ close enough to one that
$W\in A_{P/\alpha}$. The first line of \eqref{eq:annular-majorant} gives
$CB\|\Omega\|_\infty \mathsf M_\alpha u$ as a majorant. The weighted
vector-valued maximal inequality~\cite{AndersenJohn1981} gives
the same family estimate with weight $W$ and norm $\|\Omega\|_\infty$.

For the adjoint, dualize the family under the pairing integrated in
$dx\,dt/t$. Its dual action on $L^{P'}(W_*;L_t^2)$ is the original
family with the same $j_t$. In fact for test families $u_t,z_t$,
\[
 \int\langle \widetilde T_{\Omega,A;j_t}u_t,z_t\rangle\,\frac{dt}{t}
 =\int\langle u_t,T_{\Omega,A;j_t}z_t\rangle\,\frac{dt}{t}.
\]
Applying the estimates just proved at $(P',W_*)$ gives
\[
 \|\mathcal T_{j_t}u_t\|_{L^P(W;L_t^2)}
 \lesssim B C_\Omega\|u_t\|_{L^P(W;L_t^2)}
\]
for both choices of $\mathcal T_j$. This argument avoids a pointwise bound
on the output gradient. Also
\[
 |\vec S_{j_t}u_t|\lesssim
 \int_{\Sn}|\Omega(-\omega)|\mathsf M_\omega u_t\,d\sigma(\omega)
\]
and for bounded $\Omega$ we can use $C\|\Omega\|_\infty \mathsf M u_t$.
Thus $\vec S_{j_t}$ satisfies the same family bound with $B$ omitted.
Since $\sup_s\|Q_s\nabla A\|_\infty\lesssim B$, taking $u_t=Q_t^2F$
and integrating first over each $s$-section gives
\[
 \|\mathcal U F(x)\|_{\mathcal H}\lesssim
 \|\mathsf M(\mathcal T_{j_t}u_t)(x)\|_{L_t^2}+B\|\vec S_{j_t}u_t(x)\|_{L_t^2}.
\]
The maximal and square function inequalities now give the uniform
bound in \eqref{eq:block} without the factor $2^{-\delta k_2}$.

\step{Decay and summation}
On $\mathcal E_j$ we have $2^{-k_2}\le s/2^j\le2^{1-k_2}$.
By \eqref{eq:critical} at exponent $a$, for either map,
\begin{equation}\label{eq:block-decay}
\begin{aligned}
 \|\mathcal U F\|_{L^2(\mathcal H)}^2
 &\lesssim_a B^2\|\Omega\|_a^2(1+k_2)2^{-2k_2/a'}
     \sum_{j=N}^M\int_{I_{j,k_1}}\|Q_t^2F\|_2^2\,\frac{dt}t\\
 &\lesssim_a B^2\|\Omega\|_a^2(1+k_2)2^{-2k_2/a'}\|F\|_2^2 .
\end{aligned}
\end{equation}
Here we integrated in $s$ over an interval of logarithmic length
at most $\log 2$, then used disjointness in $t$.
Interpolating this estimate with the unweighted family bound for
$\mathcal U$ at an exponent on the other side of $P$ from $2$
gives \eqref{eq:block} for $W=1$. At $P=2$ use \eqref{eq:block-decay}
directly. In both cases the square root of $1+k_2$ is absorbed
by decreasing the exponential rate.

For bounded $\Omega$, use this decay at $P$ with $a=2$.
Choose $\epsilon>0$ so that $W^{1+\epsilon}\in A_P$ by reverse
H\"older for $W,W_*$. Interpolation with the uniform bound at
$(P,W^{1+\epsilon})$, with parameter $1/(1+\epsilon)$ on the
weighted estimate, proves \eqref{eq:block}. All interpolations
are on the complex-linear extensions with Hilbert-valued output.
For each pair of indices, Cauchy--Schwarz in $\mathcal H$ and
weighted duality give
\[
 \left|\sum_{j=N}^M\iint_{\mathcal E_j}
   \langle\mathcal L_{s,j} Q_t^2F,Q_s H\rangle\dnu\right|
 \lesssim B C_\Omega 2^{-\delta k_2}\|F\|_{L^P(W)}\|H\|_{L^{P'}(W_*)}.
\]
The sum converges by \eqref{eq:multiplicity}, since there are only
$O_\theta(1+k_2)$ choices of $k_1$.

\subsection{Short annuli and the separated gradient}\label{sec:short}

The short annuli give a term with decay in $s/t$ and a
paraproduct with no such decay. We record the two estimates
needed for both choices of $(P,W)$. First, for $\beta>0$,
\begin{equation}\label{eq:schur}
 \iint_{s\le t}(s/t)^\beta\int_{\R^n}
 \mathsf M(Q_t F)|Q_s H|\,dx\dnu
 \lesssim_\beta\|F\|_{L^P(W)}\|H\|_{L^{P'}(W_*)}.
\end{equation}
Indeed, the scale kernel integrates to $1/\beta$ in either variable.
Apply Schur's test pointwise in $x$, then weighted H\"older and the
vector-valued maximal and square function inequalities.

Second, for $b\in\BMO$ we need the uniform paraproduct bound
\begin{equation}\label{eq:paraproduct}
 \left|\iint_{\mathcal D_\le}\langle(Q_s b)Q_t^2 F,Q_s H\rangle\dnu\right|
 \lesssim \|b\|_{\BMO}\|F\|_{L^P(W)}\|H\|_{L^{P'}(W_*)}.
\end{equation}
We track both cutoffs to ensure that the bound is uniform.
By Rubio de Francia extrapolation~\cite{CruzUribeMartellPerez2011,Rubio1984}
applied to the corresponding linear operator, it suffices to prove
this for $P=2$, $W\in A_2$. The kernel $p_r$ of $P_r$ satisfies
\[
 |p_r|\lesssim r^{-n}\chi_{B(0,2r)} .
\]
The size bound follows by integrating the kernels for $t\ge r$,
and the support follows from $P_r=\mathrm{Id}-\int_0^r Q_t^2\,dt/t$.
With the cutoffs relabeled as in Section~\ref{sec:original}, the
integral of $Q_t^2 F$ in $dt/t$ for a given $s\le\epsilon_1^{-1}$ is
$F_s=P_{\max(s,\epsilon_1)}F-P_{\epsilon_1^{-1}}F$.
For $s>\epsilon_1^{-1}$ set $F_s=0$.

Put $d\mu=|Q_sb(x)|^2W(x)\,dx\,ds/s$. For $x\in I$, $s\le\ell(I)$,
we can replace $b$ by $b_I^0=(b-m_{3I}b)\chi_{3I}$.
Using a reverse H\"older exponent $\rho>1$ of $W$, the square
function estimate and John--Nirenberg, we get
\[
 \mu(I\times(0,\ell(I)])\lesssim
 \|W\|_{L^\rho(I)}\|b_I^0\|_{2\rho'}^2
 \lesssim W(I)\|b\|_{\BMO}^2.
\]
On the dyadic box $D(I)=I\times(\ell(I)/2,\ell(I)]$, both averaging
radii in $F_s$ are at least $s$. For either radius $r$, a cube of
side $C_n r$ contains $I$ and $B(x,2r)$, so $|F_s|\lesssim\inf_I \mathsf M F$.
The dyadic Carleson embedding for $W\,dx$ gives
\[
 \int |F_s|^2\,d\mu\lesssim\sum_I(\inf_I \mathsf M F)^2\mu(D(I))
 \lesssim\|b\|_{\BMO}^2\|\mathsf M F\|_{L^2(W)}^2.
\]
Indeed, $\sum_{I\subseteq J}\mu(D(I))\lesssim\|b\|_{\BMO}^2 W(J)$,
and the infimum of $\mathsf M F$ on $I$ is bounded by its $W$-average.
Cauchy--Schwarz and the square function estimate for $W^{-1}$ give
\[
 \left|\int_{\epsilon_2}^{1/\epsilon_2}
       \langle(Q_s b) F_s,Q_s H\rangle\frac{ds}s\right|
 \lesssim \|b\|_{\BMO}\|F\|_{L^2(W)}\|H\|_{L^2(W^{-1})}.
\]
All constants are uniform in the cutoffs for bounded $[W]_{A_2}$,
as needed for \eqref{eq:paraproduct}.

\step{The short sum}
For $d=s^\theta t^{1-\theta}$ write
\[
 Q_s\mathcal T_{<d}Q_t=H_{s,t}+(Q_s\mathcal T^{N,M}1)Q_t-(Q_s\mathcal T_{\ge d}1)Q_t,
 \quad H_{s,t}=Q_s\mathcal T_{<d}Q_t-(Q_s\mathcal T_{<d}1)Q_t .
\]
For $\zeta\in C_c^\infty(B(0,3))$ equal to one on $B(0,2)$,
the kernel of $H_{s,t}$ is the pairing
\[
 \left\langle\psi_s(x-\cdot),\mathcal T_{<d}
 \big[\zeta((\cdot-x)/d)(\psi_t(\cdot-y)-\psi_t(x-y))\big]\right\rangle .
\]
Indeed, $|x-z|\le s$ and $|z-u|<d$ imply $|x-u|\le2d$.
Since the short indices form one interval, \eqref{eq:weak-testing}
applies on $B(x,3d)$ with no factor counting the annuli.
The two test factors are bounded by
\[
 C s^{-n}(1+d/s),\qquad C t^{-n}(d/t)\chi_{\{|x-y|\le4t\}},
\]
respectively, by the mean value theorem. Multiplying by
$C d^n B\|\Omega\|_1$ yields
\[
 |H_{s,t}(Q_t F)(x)|\lesssim B\|\Omega\|_1
 (d/s)^{n+1}(d/t)\mathsf M(Q_tF)(x) .
\]
The scale factor equals $(s/t)^{(n+2)\theta-(n+1)}$, with positive
exponent. Also, by \eqref{eq:constant-decay},
\[
 \|Q_s\mathcal T_{\ge d}1\|_\infty\lesssim B\|\Omega\|_1
 \sum_{2^j\ge d}(s/2^j)^{1/2}
 \lesssim B\|\Omega\|_1(s/t)^{(1-\theta)/2}.
\]
Thus \eqref{eq:schur} handles both errors, since
$|Q_t^2F|\lesssim \mathsf M(Q_tF)$. Apply \eqref{eq:paraproduct} to $\mathcal T^{N,M}1$
using \eqref{eq:test} at $q=a$ or, for bounded kernels, at $q=2$.

\step{Restoring the gradient in the adjoint}
It remains to estimate the term involving
$(Q_s\nabla A)\cdot\vec S_{\ge d}Q_t^2g$ paired with $Q_s f$.
Write $\vec S_{\ge d}=\vec S_{N,M}-\vec S_{<d}$ for the corresponding
sums. Component $k$ of $\vec S_{N,M}$ is $C_\omega^{N,M}$ with
$\omega(\theta)=-\theta_k\Omega(-\theta)$ of mean zero by \eqref{eq:1.1}.
Lemma~\ref{lm:conv} gives
\[
 \|\vec S_{N,M}g\|_{L^{p'}(v)}\lesssim C_\Omega\|g\|_{L^{p'}(v)}.
\]
Since convolution commutes with $Q_t^2$, \eqref{eq:paraproduct} with
$b=\partial_k A$ and input $(\vec S_{N,M}g)_k$ handles the full sum.
For the kernel $\vec k_j$ of $\vec S_j$, cancellation gives
\[
 \vec k_j*\psi_t(x)=\int\vec k_j(z)[\psi_t(x-z)-\psi_t(x)]\,dz .
\]
For $2^j<d\le t$ the difference vanishes outside $|x|\le2t$
on the support of $\vec k_j$. Using
$\int|z||\vec k_j(z)|\,dz\lesssim2^j\|\Omega\|_1$ and summing,
\[
 \left|\sum_{2^j<d,\,N\le j\le M}\vec k_j*\psi_t(x)\right|
 \lesssim\|\Omega\|_1 t^{-n}\chi_{\{|x|\le2t\}}\,d/t .
\]
Now $d/t=(s/t)^\theta$ and $\|Q_s\nabla A\|_\infty\lesssim B$,
so \eqref{eq:schur} with $F=g$, $H=f$ gives the required bound.

\subsection{Finite sums and the principal value}\label{sec:limit}
Combining the two regions proves
$|\mathcal B(f,g)|\lesssim B C_\Omega\|f\|_{\Lpw}\|g\|_{\Lpv}$.
For fixed $N,M$ the operator $\TN$ is bounded on $L^2$ by
\eqref{eq:annular-majorant} and the directional maximal inequality.
Hence \eqref{eq:reproducing} gives
\[
 \mathcal B(f,g)=
 \left\langle\TN\int_{\epsilon_1}^{1/\epsilon_1}Q_t^2f\,\frac{dt}t,
 \int_{\epsilon_2}^{1/\epsilon_2}Q_s^2g\,\frac{ds}s\right\rangle
 \longrightarrow\langle\TN f,g\rangle .
\]
Duality now gives \eqref{eq:bases} uniformly in $N,M$. For $w\in A_p$ satisfying
\eqref{eq:RHpair} and $\Omega\in L^{q,\infty}(\Sn)$ satisfying
\eqref{eq:1.1}, Lemma~\ref{lm:transfer} gives
\begin{equation}\label{eq:finite-bounds}
 \sup_{N\le M}\|\TN f\|_{\Lpw}
 \lesssim B\|\Omega\|_{q,\infty}\|f\|_{\Lpw}.
\end{equation}
The supremum in \eqref{eq:finite-bounds} is outside the norm.
Sections~6.2 and~6.3 treat the pointwise supremum. The endpoint cases
$p=q'$ and $p=q$ follow from the last part
of Lemma~\ref{lm:transfer}, since the convolution in the separated
gradient term was estimated before the angular decomposition.

For $f\in C_c^\infty$ and almost every $x$, Morrey's inequality
at an $L^m$ Lebesgue point of $\nabla A$, $m>n$, gives
\[
 \sup_{\theta\in\Sn}|\delta_{r,\theta}A(x)-\nabla A(x)\cdot\theta|
 \lesssim\left(\frac{1}{|B(x,2r)|}\int_{B(x,2r)}|\nabla A(z)-\nabla A(x)|^m\,dz\right)^{1/m}
 \longrightarrow0 .
\]
Define
\[
\begin{aligned}
 J_x(r)&=\int_{\Sn}\Omega(\theta)\delta_{r,\theta}A(x)f(x-r\theta)\,d\sigma(\theta),\\
 G_x(r)&=\int_{\Sn}\Omega(\theta)\delta_{r,\theta}A(x)
             \theta\cdot\nabla f(x-r\theta)\,d\sigma(\theta).
\end{aligned}
\]
Then $J_x(0+)=0$ by \eqref{eq:1.1}. Both functions vanish for large
$r$ and $G_x\in L^1(0,\infty)$. On compact subintervals of $(0,\infty)$,
$J_x$ is absolutely continuous by the radial identity in
Lemma~\ref{lm:test} and H\"older on annuli with any $1<a<q$,
using $\Omega\in L^a$ and $\nabla A\in L^{a'}_{\rm loc}$.
The radial integrand of the operator is $-J_x'-G_x$. Thus
\[
\begin{aligned}
 \TN f(x)&=\int_0^\infty\Phi_{N,M}'J_x\,dr-
                  \int_0^\infty\Phi_{N,M}G_x\,dr,\\
 T_{\Omega,A}^\rho f(x)&=J_x(\rho)-\int_\rho^\infty G_x\,dr ,
\end{aligned}
\]
where $T^\rho$ restricts to $|x-y|>\rho$. The derivative
$\Phi_{N,M}'$ has uniformly bounded $L^1$ norm and is supported on
$[2^{N-2},2^{N-1}]\cup[2^{M-1},2^M]$. Consequently both expressions
converge to $-\int_0^\infty G_x\,dr$ as the respective cutoffs
are removed. Applying Fatou's lemma to \eqref{eq:finite-bounds}
and then using density proves Theorem~\ref{thm:1.1} and its
extension to $\Omega\in L^{q,\infty}(\Sn)$.

\begin{remark}[An alternative proof of Theorem~\ref{thm:1.1}]\label{rm:comparison}
Apply Lemma~\ref{lm:transfer} directly to the full operator,
using \cite[Theorem~1.3]{HuTaoWangXue2024} for the unweighted bound
and \cite[Theorem~1.3, (1.9)]{HuTaoWangXue2026} for bounded angular
kernels. Here $L^a(\Sn)\subset L(\log L)^2(\Sn)$ for $a>1$.
For fixed $f,g\in C_c^\infty$, the principal value formula above
shows that $(\Lambda,A)\mapsto\langle T_{\Lambda,A}f,g\rangle$ is a
continuous bilinear form on the closed subspace of $L^a$ defined by
\eqref{eq:1.1} and the Banach space of symbols modulo affine
functions with norm $\|\nabla A\|_{\BMO}$. Indeed, fixing the
means of $A$ and $\nabla A$ on a unit cube gives completeness by
local Poincar\'e and John--Nirenberg inequalities. With these means
set to zero, Morrey's inequality gives $|\delta_{r,\theta}A(x)|\lesssim B r^{-n/m}$
on the relevant compact set for $m>n$, an integrable bound at zero.
For $\|f\|_d,\|g\|_{d'}\le1$,
the unweighted bound gives pointwise boundedness of this family.
Applying the uniform boundedness principle first in $\Lambda$ and
then in $A$ yields the first bound in \eqref{eq:bases} with a
constant depending only on $n,d,a$.
\end{remark}

\section{Critical decay and angular concentration}\label{sec:lower}

Fix $1<q<\infty$ and write $\tau=1/q'$. We work at $j=0$
for the lower bounds and allow arbitrary $j$ in \eqref{eq:fixed-small}.

\subsection{An equatorial band and a tangential derivative}
The angular band will confine the interaction to a thin slab.
Within that slab the gradient of the symbol is a lacunary sum,
whose size on a set of positive relative measure accounts for
the square root of the logarithm.
Write $x=(x',x_n)\in\R^{n-1}\times\R$. For a positive integer
$m$ put $s=\lambda_m=2^{-m}$ and define
\begin{equation}\label{eq:band}
 \Omega_m(\theta)=s^{-1/q}\chi_{\{|\theta_n|\le cs\}},
 \qquad 0<c<1/4 .
\end{equation}
For fixed $c$ the band has measure comparable to $s$, even for
$n=2$. Hence $\|\Omega_m\|_{q,1}=\|\Omega_m\|_q\asymp1$ and
$\|\Omega_m\|_1\asymp s^\tau$. Each $\Omega_m$ is even
and satisfies \eqref{eq:1.1}.

Choose a real $\chi_1\in C_c^\infty((-32,32))$ equal to one on
$[-16,16]$. Put
\begin{equation}\label{eq:symbol-example}
 A_m(x)=\sum_{k=1}^m
       \frac{\sin(2\pi 2^kx_1)}{2\pi 2^k}\chi_1(2^kx_n),
 \qquad
 \mathcal C_m(t)=\sum_{k=1}^m\cos(2\pi 2^kt).
\end{equation}
Then $\|A_m\|_\infty\lesssim1$ and
$\nabla A_m(x)=e_1\mathcal C_m(x_1)$ for $|x_n|\le16s$.
In particular, the normal derivative vanishes on this slab.

The gradient $b_k$ of the $k$th summand of $A_m$ satisfies
\[
 |b_k(x)|\le C\chi_{\{|x_n|\le32\,2^{-k}\}},\qquad
 \|\nabla b_k\|_\infty\le C2^k .
\]
For a cube $I$ of side $l$ and center $c_I$, subtract
$b_I^0=\sum_{2^kl\le1}b_k(c_I)$, with $1\le k\le m$ understood.
For the remaining terms, use the fraction of $I$ occupied by the
support of $b_k$. Then
\[
 \frac1{|I|}\int_I|\nabla A_m-b_I^0|
 \lesssim \sum_{2^kl\le1}2^kl+
             \sum_{2^kl>1}\frac{2^{-k}}l\lesssim1 .
\]
Replacing $b_I^0$ by the mean costs at most a factor of two, so $\|\nabla A_m\|_{\BMO}\lesssim1$.

For any fixed bounded interval $J$ of positive length,
\begin{equation}\label{eq:lacunary}
 \int_J \mathcal C_m(t)^2\,dt=\tfrac12 m|J|+O(1),\qquad
 \int_J |\mathcal C_m(t)|\,dt\lesssim_J\sqrt m .
\end{equation}
The diagonal errors are bounded in sum by $C\sum_k2^{-k}$.
For $k>l$, $2^k\pm2^l\ge2^{k-1}$, so the off-diagonal integrals
sum in absolute value to at most $C\sum_k k2^{-k}$.

We also have $\int_J \mathcal C_m^4\lesssim_J m^2$. Indeed, cover $J$ by
complete periods and count zero frequencies. Two powers of two
on each side give $O(m^2)$ solutions by binary expansion. The only
three-to-one relation is $2^k+2^k+2^{k+1}=2^{k+2}$ up to permutation.
By \eqref{eq:lacunary} and Cauchy--Schwarz, for sufficiently
small $\kappa>0$ and large $m$,
\begin{equation}\label{eq:large-set}
 |\{t\in J:|\mathcal C_m(t)|\ge 2\kappa\sqrt m\}|\gtrsim_J1 .
\end{equation}
In fact the complement contributes at most $4\kappa^2m|J|$
to the second moment.

\subsection{A common thin slab test}\label{sec:slab}
Keep $s=2^{-m}$. The superscript $(m)$ denotes the data $(\Omega_m,A_m)$,
so $T_0^{(m)}=T_{\Omega_m,A_m;0}$. Choose small open rectangles
$Y',X'$ in $\R^{n-1}$ about $0,r_0e_1$, respectively, so that $y_1\le r_0/4$ on $\overline{Y'}$ and $x_1\ge3r_0/4$
on $\overline{X'}$. This choice will also place the two rectangles
in the constant regions of $\gamma$ in Theorem~\ref{thm:threshold}. For $y'\in Y'$, $x'\in X'$ and
$|x_n|,|y_n|\le 3s$, we can ensure that
\[
 x_1-y_1\ge c_0,\qquad \varphi(|x-y|)\ge c_0>0
\]
for all large $m$. Choose smooth cutoffs $0\le u,v\le1$ supported in
$Y',X'$ and equal to one on smaller rectangles $Y'_0,X'_0$, respectively.
Apply \eqref{eq:large-set} to the first coordinate interval of $Y'_0$.
Choose a smooth odd function $\eta$ with
$|\eta|\le1$, $t\eta(t)\ge0$, vanishing for $|t|\le\kappa$
and equal to $\operatorname{sgn}t$ for $|t|\ge2\kappa$. Set
\[
 u_m(y')=u(y')\eta(\mathcal C_m(y_1)/\sqrt m).
\]

The normal profile $\rho(t)=\int_{\R^{n-1}}\psi(z',t)\,dz'$ is real
and even. It is nonzero by $\widehat\rho(t)=\widehat\psi(te_n)$ and
\eqref{eq:normalization}. Since $(\rho*\rho)(0)=\|\rho\|_2^2>0$,
choose $c$ in \eqref{eq:band} so that $(\rho*\rho)(t)\ge c_1>0$
for $|t|\le3c$, and then choose
$0<\delta<\min(c,cc_0)$. Let $J_s=[\delta s,2\delta s]$ and take
$0\le\chi_0\le1$ smooth, supported in $(\delta,2\delta)$ and equal
to one on its middle half. Define
\[
 f_m(y)=u_m(y')\chi_0(y_n/s),\qquad
 g_m(x)=v(x')\chi_0(x_n/s).
\]
Both have $L^2$ norms comparable to $\sqrt{s}$ and
$\int|f_m|\gtrsim s$ by \eqref{eq:large-set}.

\step{The sign of the Taylor remainder}
On the above rectangles for $|x_n|,|y_n|\le3s$,
\begin{equation}\label{eq:sign}
 R_{A_m}(x,y)u_m(y')\le
 (2\|A_m\|_\infty-c_0\kappa\sqrt m)|u_m(y')|
 \le -c_2\sqrt m\,|u_m(y')|
\end{equation}
for large $m$. On $X'\times J_s$ and $Y'\times J_s$ we have
$|x_n-y_n|\le\delta s\le cs|x-y|$. Thus
\begin{equation}\label{eq:slab-lower}
 T_0^{(m)} f_m(x)\le -c_3 s^\tau\sqrt m\qquad (x\in X'\times J_s).
\end{equation}
This sign will allow us to test
the full integral in Section~\ref{sec:threshold}.

\step{The two localizations}
Put $F_m(y)=u_m(y')\rho(y_n/s)$ and $H_m(x)=v(x')\rho(x_n/s)$.
Their $L^2$ norms are $O(\sqrt s)$. Keeping the normal translation
in the convolution and estimating only the tangential difference gives
\begin{equation}\label{eq:translations}
 \begin{aligned}
 Q_s F_m(y)&=u_m(y')(\rho*\rho)(y_n/s)+O(m^{-1/2}),\\
 Q_s H_m(x)&=v(x')(\rho*\rho)(x_n/s)+O(s).
 \end{aligned}
\end{equation}
For example, the first difference is
\[
 \int\psi(z)[u_m(y'-sz')-u_m(y')]\rho(y_n/s-z_n)\,dz .
\]
It is $O(m^{-1/2})$ since $s\|\nabla u_m\|_\infty\lesssim s+
s m^{-1/2}\sum_{k=1}^m 2^k$. For the second use $s\|\nabla v\|_\infty\lesssim s$.
The tangential supports of the errors grow by at most $s$.
Their normal supports lie in $|y_n|\le2s$ and $|x_n|\le2s$, respectively.

Consider $\langle T_0^{(m)} f_m,Q_s H_m\rangle$ and
$\langle T_0^{(m)} Q_s F_m,g_m\rangle$. For the main terms in \eqref{eq:translations}, the factor
$\chi_0$ restricts one normal coordinate to $J_s$. The angular restriction $|x_n-y_n|\le cs|x-y|$ and $|x-y|\le1$
force the other to have modulus at most $(2\delta+c)s\le3cs$.
Thus the factor $\rho*\rho$ is positive and \eqref{eq:sign} applies
throughout. Restrict both normal variables to the middle half of
$J_s$, the tangential variables to $X'_0,Y'_0$ and $y_1$ to the
set in \eqref{eq:large-set}. Each main term is at most
$-c_4s^{2-1/q}\sqrt m$. The two normal integrations give $s^2$, the height
of the band gives $s^{-1/q}$, and the tangential set used above has
measure bounded below independently of $m$. The error in either
pairing is bounded by
\[
 Cs^{2-1/q}(s+m^{-1/2})\int_J(1+|\mathcal C_m(t)|)\,dt
 \lesssim s^{2-1/q},
\]
where $J$ now contains the enlarged first coordinate support.
Here the two normal intervals have length $O(s)$, and
$|R_{A_m}(x,y)|\lesssim1+|\mathcal C_m(y_1)|$ on these supports. Thus the
error is smaller than the main term by a factor $O(m^{-1/2})$.

Since $Q_s$ is self-adjoint, the first pairing tests $Q_sT_0^{(m)}$.
The second tests $G_{s,0}^{(m)}$ up to the correction
$\langle(Q_s\nabla A_m)\cdot\vec S_0^{(m)}g_m,F_m\rangle$,
of size $O(s^{1+\tau})$ since $\|Q_s\nabla A_m\|_\infty\lesssim1$
and $\|\vec S_0^{(m)}\|_{2\to2}\lesssim\|\Omega_m\|_1$.
Dividing by the corresponding products of norms proves
\eqref{eq:critical-lower}.

\step{Averaging errors}
For $e(\xi)=\int_0^1|\widehat\psi(t\xi)|^2\,dt/t$, $E_\lambda$
has multiplier $e(\lambda\xi)$. This function of $|\lambda\xi|$
is nondecreasing and strictly positive away from zero by analyticity
and \eqref{eq:normalization}. If $h\in L^2$ is supported in a slab of normal
width $C_*s$, Cauchy--Schwarz in the normal variable and Plancherel
in the other variables give
\[
 \int_{|\xi_n|\le b/s}|\widehat h(\xi)|^2\,d\xi
 \le 2b C_*\|h\|_2^2 .
\]
Take $2bC_*\le1/2$. For $\lambda\ge s$ the remaining frequencies
satisfy $e(\lambda\xi)\ge e(be_n)$, whence
$\|E_\lambda h\|_2\ge 2^{-1/2}e(be_n)\|h\|_2$.
By the band restriction, $h=T_0^{(m)} f_m$ is supported in
$|x_n|\le(2\delta+c)s$. Applying this observation to \eqref{eq:slab-lower}
gives
\begin{equation}\label{eq:slab-E}
 \|E_\lambda T_0^{(m)} f_m\|_2\gtrsim s^\tau\sqrt m\,\|f_m\|_2
 \qquad(s\le\lambda\le2s).
\end{equation}
For each small $\lambda$ choose $s=2^{-m}\le\lambda<2s$.
Then $D_q(\lambda)\asymp s^\tau\sqrt m$, so normalizing the data
proves the lower bound in \eqref{eq:square-sharp} using $j=0$ alone.

\subsection{Sharpness for fixed data}\label{sec:fixed}\leavevmode\nopagebreak
\step{Decay for a fixed angular function}
Split $\Omega$ at height $K>0$ into $\Omega_{\le K}$ and
$\Omega_{>K}$. By linearity apply \eqref{eq:critical} at $q$
to the high part and at a finite $r>q$ to the bounded part.
For $s=\lambda 2^j$ and $\|\nabla A\|_{\BMO}\le1$,
\[
 \frac{N_T(s,j)+N_G(s,j)}{D_q(\lambda)}
 \le C_q\|\Omega_{>K}\|_q+
       C_r\|\Omega_{\le K}\|_r\,\lambda^{1/r'-1/q'} .
\]
No cancellation is needed on either piece. Since $1/r'-1/q'>0$,
letting $\lambda\downarrow0$ and then $K\to\infty$ proves
\eqref{eq:fixed-small} with the stated uniformity.

\step{One fixed kernel and symbol}
Let $m_i=2^i$, $s_i=2^{-m_i}$ and $z_i=100i e_n$.
For $\boldsymbol a=(a_i)_{i\ge1}$ use \eqref{eq:band} and \eqref{eq:symbol-example} to define
\[
 \Omega_{\boldsymbol a}=\sum_{i\ge1}a_i\Omega_{m_i},\qquad
 A_*(x)=\sum_{i\ge1}A_{m_i}(x-z_i),\qquad 0\le a_i\le1 .
\]
For $1\le r<q$, $\|\Omega_{m_i}\|_r\lesssim s_i^{1/r-1/q}$, so
the angular series converges absolutely in $L^r$ and \eqref{eq:critical}
applies for $1<r<q$. The kernel is nonnegative and even. Set it to zero
on the equator.
The symbol is smooth by local finiteness. A cube of side $l<1$
meets at most one slab, so the estimate in Section~5.1 applies. A cube of side
$l\ge1$ meets $O(1+l)$ slabs, each contributing at most
$Cl^{n-1}\sum_{k\ge1}2^{-k}$ to the integral of $|\nabla A_*|$
by the support bounds for $b_k$. Thus $\|\nabla A_*\|_{\BMO}\lesssim1$.

\step{Separation of the angular scales}
For $j=0$ consider the three operators
\[
 Q_sT_{\Lambda,A_*;0},\qquad G_{s,0},\qquad E_sT_{\Lambda,A_*;0}
\]
with the same data $(\Lambda,A_*)$. Denote the sum of their $L^2$
operator norms by $\mathcal N_\Lambda(s)$. For every $1<r<\infty$,
\[
 \mathcal N_\Lambda(s)\lesssim_r\|\Lambda\|_r D_r(s),\qquad 0<s\le1 .
\]
For the last operator integrate \eqref{eq:critical} using
$E_s=\int_0^s Q_t^2\,dt/t$ and
$\int_0^s D_r(t)\,dt/t\lesssim_r D_r(s)$.
Fix $1<r_-<q<r_+<\infty$ and let $\nu=\min_\pm|1/q-1/r_\pm|$.
For $s=2^{-k}$, $k\ge0$ real, choose $r=r_+$ if $k\ge m_\ell$
and $r=r_-$ otherwise. Since
$\|\Omega_{m_\ell}\|_r\lesssim s_\ell^{1/r-1/q}$, we obtain
\begin{equation}\label{eq:off}
 \frac{\mathcal N_{\Omega_{m_\ell}}(s)}{D_q(s)}
 \lesssim (s/s_\ell)^{1/q-1/r}
 \le 2^{-\nu|k-m_\ell|}.
\end{equation}
The angular series converges in $L^{r_-}$, so the operator series
converge in norm at every fixed $s$.

At $s=s_i$ translate the tests of Section~\ref{sec:slab} by $z_i$.
The unit annulus and the support of $Q_{s_i}$ exclude all other
translates of the symbol on these tests. In particular,
$T_{\Omega_{m_i},A_*;0}$ applied to the translated $f_{m_i}$ gives
exactly the translate of $T_0^{(m_i)}f_{m_i}$. We apply \eqref{eq:slab-E} only
to this single-band output. For all three operators, \eqref{eq:off}
controls the remaining bands in operator norm. By the reverse
triangle inequality, for $\Lambda=\Omega_{\boldsymbol a}$ the minimum
of the three norms at $s_i$, divided by $D_q(s_i)$, is at least
\begin{equation}\label{eq:common-lower}
 c_*a_i-C\sum_{\ell\ne i}a_\ell 2^{-\nu|m_i-m_\ell|}
 \ge c_*a_i-C'2^{-\nu m_i/2}.
\end{equation}
Indeed, $|m_i-m_\ell|\ge m_i/2$ for $\ell\ne i$, and at most
two indices occur at each distance.

Take $a_i=i^{-2}$. The separation of the scales makes the error
in \eqref{eq:common-lower} negligible compared with $a_i$. The bands $\mathcal B_i=\{|\theta_n|\le cs_i\}$
are nested. Between consecutive heights
$H_{i-1}$ and $H_i=\sum_{\ell\le i}a_\ell s_\ell^{-1/q}$
($H_0=0$), the superlevel set of $\Omega_{\boldsymbol a}$ equals
$\mathcal B_i$ up to null sets. Hence
\begin{equation}\label{eq:lor-band}
 \|\Omega_{\boldsymbol a}\|_{q,1}
 =\sum_i a_i s_i^{-1/q}\sigma(\mathcal B_i)^{1/q}
 \asymp\sum_i a_i<\infty .
\end{equation}
Since $i^{-2}m_i^{1/2-\gamma}\to\infty$ for every $\gamma<1/2$,
\eqref{eq:common-lower} proves \eqref{eq:fixed-large} and the
corresponding assertion for $Z_s$.

\begin{remark}[The weak angular endpoint]\label{rm:weak}
The upper bound \eqref{eq:critical} extends to weak $L^q$.
For $\|\Omega\|_{q,\infty}=1$, split at $b=\lambda^{-1/q}$.
The distribution bound gives
\[
 \|\Omega_{>b}\|_{r_-}\lesssim b^{1-q/r_-},\qquad
 \|\Omega_{\le b}\|_{r_+}\lesssim b^{1-q/r_+}.
\]
Neither part requires cancellation, and
$D_r(\lambda)b^{1-q/r}=D_q(\lambda)$ for both exponents.
The limit in \eqref{eq:fixed-small} can fail for a fixed weak
$L^q$ kernel. Take $a_i=1$ for all $i$. The geometric increase of the band heights gives
$\Omega_{\boldsymbol a}\lesssim|\theta_n|^{-1/q}$ a.e., while each
$\mathcal B_i\setminus\mathcal B_{i+1}$ contributes at least a
fixed positive constant to $\int_{\Sn}|\Omega_{\boldsymbol a}|^q\,d\sigma$. Thus
$\Omega_{\boldsymbol a}\in L^{q,\infty}\setminus L^q$.
By \eqref{eq:common-lower} all three normalized norms are bounded
away from zero along $s_i$ for large $i$. At $\sqrt{s_i s_{i+1}}$ they tend to zero
by summing \eqref{eq:off} over distances at least $m_i/2$.
\end{remark}

\section{Maximal truncations and the range of weights}\label{sec:max}

\subsection{The square function of annular averaging errors}\label{sec:Z}

For the data $(\Lambda,A)$ write $T_j=T_{\Lambda,A;j}$ and use
$Z_\lambda$, $\mathcal S_\lambda$, $\vec S_j$ and $G_{t,j}$ as before.
Let $1<a<\infty$, $\sigma_0=1/a'$ and $0<\lambda\le1$. Without angular
cancellation we prove
\begin{equation}\label{eq:maxerr}
 \|\mathcal S_\lambda f\|_2
 \le\left(\sum_j\left\|\int_0^\lambda|Q_{r2^j}^2T_jf|\,\frac{dr}{r}
                      \right\|_2^2\right)^{1/2}
 \lesssim_a B\|\Lambda\|_{a,\infty}D_a(\lambda)\|f\|_2 .
\end{equation}
The integral controls the total variation of $r\mapsto E_{r2^j}T_j f$
on $(0,\lambda]$. The point is to sum in $j$ without losing a
second factor of $\sqrt{L(\lambda)}$. We first treat high frequencies
on both sides of $T_j$, then localize the output at a fixed frequency
relative to $2^{-j}$. Only after this square summation do we integrate
over the continuous parameter $r$.

We first assume
$B=\|\Lambda\|_a=1$ and take $f$ in the Schwartz class.
By \eqref{eq:annular-majorant} with $1<\alpha<\min(2,a)$ and the directional
maximal bound at $2/\alpha$, $\sup_j\|T_j\|_{2\to2}\lesssim1$.

The kernel $p_s$ of $P_s$ is $s^{-n}p_1(\cdot/s)$. Differentiating
the kernel integral over $t\ge s$ gives
$|\partial^\nu p_s|\lesssim_\nu s^{-n-|\nu|}$.
As in the proof of \eqref{eq:paraproduct}, $p_s$ is supported in
$B(0,2s)$. With $e$ as in Section~\ref{sec:slab}, we have
\[
 \int p_s=1,\qquad 1-\widehat p_1(\xi)=e(\xi)
  =\int_0^{|\xi|}|\widehat\psi(t e_n)|^2\,\frac{dt}{t}
  \lesssim\min(1,|\xi|).
\]
If $K$ is the first nonzero Taylor order of $\widehat\psi(t e_n)$
at zero, then $K\ge2$ by evenness and cancellation. In particular
\[
 e(\xi)\asymp|\xi|^{2K}\quad (|\xi|\le1),\qquad
 |\widehat\psi(\xi)|^2\lesssim e(\xi)\quad(\xi\in\R^n).
\]

\step{High frequencies on both sides}
We first prove
\begin{equation*}\tag{6.1a}\label{eq:hh}
 \left(\sum_j\|E_{\lambda 2^j} T_j E_{\lambda 2^j} f\|_2^2\right)^{1/2}
 \lesssim D_a(\lambda)\|f\|_2 .
\end{equation*}
For the $j$th summand set $s=\lambda 2^j$.
Put $b=\nabla A$ and $H_t=(Q_t b)Q_t f$. To sum the gradient
correction we extract a vector field independent of $j$. This field
\[
 H=\int_0^\infty P_t H_t\,\frac{dt}{t}
 \quad\text{satisfies}\quad \|H\|_2\lesssim\|f\|_2 .
\]
Indeed, pairing with $g$ uses Cauchy--Schwarz, \eqref{eq:normalization}
and $\int_0^\infty\|(Q_t b)P_t g\|_2^2\,dt/t\lesssim\|g\|_2^2$
componentwise, by the Carleson embedding in the proof of
\eqref{eq:paraproduct} with weight one. For any interval $J\subset(0,\infty)$, the same argument bounds
the norm of the integral over $J$ by
$C(\int_J\|Q_t f\|_2^2\,dt/t)^{1/2}$. This proves strong convergence. Also
$\|H_t\|_2\lesssim\|Q_tf\|_2$ by cancellation of $\psi$.

By the definition of $G_{t,j}$, $T_jQ_t^2 f=G_{t,j}^*Q_t f-\vec S_j^* H_t$.
Split $H_t=P_tH_t+E_tH_t$ and complete the integral defining $H$ to get
\begin{equation}\label{eq:highmax}
\begin{aligned}
 E_s T_j E_s f={}&
 \int_0^s E_s G_{t,j}^*Q_t f\,\frac{dt}{t}
 -E_s\vec S_j^*H\\
 &-\int_0^s E_s\vec S_j^*E_t H_t\,\frac{dt}{t}
 +\int_s^\infty E_s\vec S_j^*P_t H_t\,\frac{dt}{t}.
\end{aligned}
\end{equation}
Here $\vec S_j^*$ acts on vector fields and $H$ is independent of
$j$. For $0<\epsilon<s<D$, replace the input $E_s f$ by
$\int_\epsilon^s Q_t^2 f\,dt/t$, use $\int_\epsilon^D P_tH_t\,dt/t$
for $H$ and truncate the three integrals to $(\epsilon,D)$.
This gives an exact identity. The following bounds justify passage
to the limit in $L^2$.

The multiplier bound of Section~\ref{sec:single} gives
\[
 |m_{E_s\vec S_j^*}(\xi)|
 \lesssim \min(1,s|\xi|)(1+2^j|\xi|)^{-\sigma_0}.
\]
For $\xi\ne0$ the sum of the squares is bounded by a constant times
\[
 \lambda^2\sum_{2^j|\xi|\le1}(2^j|\xi|)^2+
 \lambda^2\sum_{1<2^j|\xi|\le1/\lambda}(2^j|\xi|)^{2-2\sigma_0}+
 \sum_{2^j|\xi|>1/\lambda}(2^j|\xi|)^{-2\sigma_0}
 \lesssim_a\lambda^{2\sigma_0}.
\]
Thus by Plancherel the $\ell^2_j(L^2)$ norm of the second term is at most
$C\lambda^{\sigma_0}\|f\|_2$. For the last two terms we use
\[
 \|E_s\vec S_j^* E_t\|_{2\to2}\lesssim (2^{-j}t)^{\sigma_0}
 \quad(t\le s),\qquad
 \|E_s\vec S_j^* P_t\|_{2\to2}
 \lesssim \lambda^{\sigma_0}(s/t)^{1-\sigma_0}\quad(t\ge s).
\]
The first bound uses $E_t$ in place of $E_s$. For the second use
$s|\xi|(2^j|\xi|)^{-\sigma_0}|\widehat p_1(t\xi)|$ and the rapid decay
of $\widehat p_1$.

By \eqref{eq:critical} the first integrand in \eqref{eq:highmax}
is bounded in $L^2$ by $C D_a(2^{-j}t)\|Q_t f\|_2$ for $t\le s$.
Thus each of the three integrals is bounded in $L^2$ by
\[
 C D_a(\lambda)\int_0^\infty
     \min(t/s,s/t)^{c}\|Q_t f\|_2\,\frac{dt}{t},
 \qquad c=\tfrac12\min(\sigma_0,1-\sigma_0).
\]
Here $L(2^{-j}t)=L(\lambda)+\log(s/t)$ for $t\le s$.
The scale kernel has bounded integral in $dt/t$ and bounded sum
over $s=\lambda2^j$, uniformly in the other variable. Cauchy--Schwarz
and \eqref{eq:normalization} now give \eqref{eq:hh}.

\step{A fixed relative output frequency}
Each $t>0$ belongs to at most $1+\lfloor\log_2(1/\lambda)\rfloor$
of the intervals $[\lambda 2^j,2^j]$. Estimating the input separately
on each interval could therefore cost an extra factor of
$\sqrt{L(\lambda)}$, so we decompose the output first. Write $m(uD)$
for the Fourier multiplier $m(u\xi)$. Choose a smooth radial $\chi$
equal to one on $|\xi|\le1/2$ and zero for $|\xi|\ge1$, and put
$\Delta(\xi)=\chi(\xi/2)-\chi(\xi)$, $\Delta_u=\Delta(uD)$.
Fix an integer $k\ge0$. As $j$ varies, $u=2^{j-k}$ runs through the dyadic
scales exactly once. We claim
\begin{equation*}\tag{6.2a}\label{eq:outband}
 \left(\sum_j\|\Delta_{2^{j-k}} T_j f\|_2^2\right)^{1/2}
       \lesssim D_a(2^{-k})\|f\|_2 .
\end{equation*}
Let $C_u=c(uD)$ with $c$ smooth, equal to one near zero and supported
in $|\xi|\le1/8$. Split $f=E_u f+(P_u-C_u)f+C_u f$.
Since $\Delta/e$ is bounded, \eqref{eq:hh} with $\lambda=2^{-k}$
handles $E_u f$. For the second term, \eqref{eq:critical} gives
\[
 \|\Delta_u T_j\|_{2\to2}\lesssim\|E_u T_j\|_{2\to2}
 \lesssim\int_0^u D_a(2^{-j}t)\,\frac{dt}{t}\lesssim D_a(2^{-k}).
\]
Also $\sum_j\|(P_u-C_u)f\|_2^2\lesssim\|f\|_2^2$ by Plancherel,
since $\widehat p_1-c$ vanishes at zero and decays rapidly.

For the low-frequency input $C_u f$, only frequencies of $A$
comparable to $1/u$ can contribute to $\Delta_u T_j C_u f$. Take
$\Pi_u=\vartheta(uD)$ with $\vartheta$ smooth,
supported on a compact annulus and equal to one in a neighborhood
of $3/8\le|\xi|\le17/8$. With the convolutions $V_j,S_{\nu,j}$
of Section~\ref{sec:single} for $\Lambda$ (unreflected, unlike $\vec S_j$)
we have
\begin{equation*}\tag{6.2b}\label{eq:lowhigh}
 \begin{aligned}
 \Delta_u T_j C_u f
  ={}& 2^{-j}\Delta_u\big[(\Pi_u A)V_j C_u f-
                        V_j((\Pi_u A) C_u f)\big]\\
     &-\sum_{\nu=1}^n\Delta_u S_{\nu,j}\big((\Pi_u b_\nu) C_u f\big).
 \end{aligned}
\end{equation*}
Indeed, the difference of output and input frequencies lies in
the indicated annulus dilated by $1/u$. The identity holds in
tempered distributions since the input factors have smooth,
compactly supported Fourier transforms and $A$ has at most polynomial
growth by Morrey's inequality and telescoping the means of $b$.

\step{A Carleson estimate for multipliers vanishing at zero}
We give a common estimate for \eqref{eq:lowhigh} and the lowest
output frequencies below. For $m\in C_c^\infty(\R^n)$ with $m(0)=0$ put
$B_u=m(uD)b_\nu$ and $B_u^*(x)=\sup_{|h|\le u}|B_u(x+h)|$.
For any cube $I$ of side $l$, summing over dyadic $u$, we have
\begin{equation*}\tag{6.2c}\label{eq:local-sup}
 \sum_{u\le l}\int_I (B_u^*)^2\lesssim_m |I|.
\end{equation*}
Subtract $m_{8I}b_\nu$ and put $g=(b_\nu-m_{8I}b_\nu)\chi_{8I}$.
For $F_u=m(uD)g$ choose a Schwartz function $\eta$ with
$\widehat\eta=1$ near $\operatorname{supp}m$. Since
$F_u=\eta_u*F_u$, where $\eta_u(x)=u^{-n}\eta(x/u)$,
\[
 \left\|\sup_{|h|\le u}|F_u(\cdot+h)|\right\|_2
 \le \left\|\sup_{|h|\le u}|\eta_u(\cdot+h)|\right\|_1\|F_u\|_2
 \lesssim\|F_u\|_2 .
\]
Now $\sup_\xi\sum_u|m(u\xi)|^2<\infty$ by first-order vanishing
and compact support. Plancherel and John--Nirenberg give
$\sum_u\|F_u\|_2^2\lesssim\|g\|_2^2\lesssim |I|$.
For $x\in I$, $|h|\le u\le l$ and $y\in 2^{d+1}I\setminus2^d I$,
$d\ge3$, we have $|x+h-y|\gtrsim2^dl$. Kernel decay and comparison
of means bound the exterior contribution uniformly in $h$ by
$C\sum_{d\ge3}(1+d)u/(2^dl)\lesssim u/l$.
Squaring and summing proves \eqref{eq:local-sup}.

If $|H_u|\lesssim\inf_I|h|$ on every dyadic cube $I$ of side $u$,
the discrete Carleson embedding as in \eqref{eq:paraproduct} gives
\[
 \sum_u\|B_u^* H_u\|_2^2\lesssim
 \sum_{I\ {\rm dyadic}}(m_I|h|)^2\int_I(B_{\ell(I)}^*)^2
 \lesssim\|h\|_2^2 .
\]
We use this estimate for $\Pi_u b_\nu$ and for
$u^{-1}\Pi_u A=\sum_\nu m_\nu(uD)b_\nu$, where
$m_\nu(\xi)=\vartheta(\xi)\xi_\nu/(2\pi i|\xi|^2)$.

Let $\mathcal V g=\sup_j(|v_j|*|g|)$, where $v_j$ is the kernel of
$V_j$. In polar coordinates we obtain
$\mathcal V g\le C\int_{\Sn}|\Lambda(\theta)| \mathsf M_\theta g\,d\sigma(\theta)$,
and hence $\|\mathcal V g\|_2\lesssim\|g\|_2$.
If $|x-y|\le\sqrt n\,u$, the rapid decay of $\check c$ gives
$|C_u f(x)|\lesssim \mathsf M f(y)$. Applying this to $x-z,y-z$ inside
the convolution gives $|V_j C_u f(x)|\lesssim\mathcal V(\mathsf M f)(y)$.
These majorants are independent of $j,k$. Thus the embedding
with $h=\mathsf M f$ or $\mathcal V(\mathsf M f)$ controls both
products in the first line of \eqref{eq:lowhigh}. Since $2^{-j}u=2^{-k}$
and $\|V_j\|_{2\to2}\lesssim1$, their total contribution in
$\ell^2_j(L^2)$ is $O(2^{-k}\|f\|_2)$. For the second line use
$\|\Delta_u S_{\nu,j}\|_{2\to2}\lesssim2^{-k\sigma_0}$ by the
multiplier estimate in Section~\ref{sec:single}, then the embedding
with $B_u=\Pi_u b_\nu$ and $h=\mathsf M f$. This yields $C2^{-k\sigma_0}\|f\|_2$
and proves \eqref{eq:outband}.

\step{The lowest output frequencies}
We claim
\begin{equation*}\tag{6.2d}\label{eq:lowest}
 \|(\chi(2^jD)E_{\lambda 2^j}T_j f)_j\|_{\ell^2(L^2)}
 \lesssim \lambda^{2K}\|f\|_2 .
\end{equation*}
For each $j$ split $f=E_{2^j}f+(P_{2^j}-C_{2^j})f+C_{2^j}f$. On $0<|\xi|\le1$,
$e(\lambda\xi)/e(\xi)\lesssim\lambda^{2K}$. Thus the first part
is bounded by $C\lambda^{2K}\|(E_{2^j}T_jE_{2^j} f)_j\|_{\ell^2(L^2)}$
and \eqref{eq:hh} applies at parameter one. For the second use
$\|\chi(2^jD)E_{\lambda 2^j}\|_{2\to2}\lesssim\lambda^{2K}$,
the uniform bound on $T_j$ and the square sum for $P_{2^j}-C_{2^j}$.

For $C_{2^j} f$ the same square sum is unavailable, since
$C_{2^j} f\to f$ in $L^2$ as $j\to-\infty$. Instead we use the
vanishing of the Taylor remainder for affine symbols.
Choose a real radial $\Theta\in C_c^\infty$ equal to one on $|\xi|\le2$ and
put $A^{(j)}=\Theta(2^jD)A$. The difference of output and input frequencies
has modulus at most $9\cdot 2^{-j}/8$. As in \eqref{eq:lowhigh},
\[
 \chi(2^jD)T_j C_{2^j} f=\chi(2^jD)T_{\Lambda,A^{(j)};j}C_{2^j} f .
\]
Set $\mathfrak H_j(x)=2^j\sup_{|h|\le 2^j}|\nabla^2 A^{(j)}(x+h)|$.
Since $2^j\partial_k\partial_\nu A^{(j)}=m(2^jD)b_\nu$ with
$m(\xi)=2\pi i\xi_k\Theta(\xi)$, \eqref{eq:local-sup} applies.
For $|x-y|\le 2^j$ Taylor's formula gives
$|R_{A^{(j)}}(x,y)|\lesssim 2^{-j}|x-y|^2 \mathfrak H_j(x)$. On a dyadic cube
$I$ of side $2^j$ containing $x$, we have
$|C_{2^j} f(y)|\lesssim\inf_I \mathsf M f$ for $|x-y|\le 2^j$ by kernel decay,
since $|y-z|\le(1+\sqrt n)2^j$ for every $z\in I$. Consequently
\[
 |T_{\Lambda,A^{(j)};j}C_{2^j} f(x)|
 \lesssim \mathfrak H_j(x)\inf_I \mathsf M f
      \,\|\Lambda\|_1\,2^{-j}\int_{2^{j-2}}^{2^j} d\rho .
\]
The embedding with $h=\mathsf M f$ gives a square sum bounded by $C\|f\|_2^2$
before applying $\chi(2^jD)E_{\lambda 2^j}$. This proves \eqref{eq:lowest}.

\step{Summation and independent averaging scales}
Use $\mathrm{Id}=\chi(2^jD)+\sum_{k\ge0}\Delta_{2^{j-k}}$.
On the support of $\Delta(2^{j-k}\xi)$,
$e(\lambda 2^j\xi)\lesssim\min(1,\lambda2^k)$. By \eqref{eq:lowest},
\eqref{eq:outband} and the triangle inequality in $\ell^2(L^2)$,
\[
 \|(E_{\lambda 2^j}T_j f)_j\|_{\ell^2(L^2)}
 \lesssim\left(\lambda^{2K}+\sum_{k\ge0}
      \min(1,\lambda 2^k)2^{-k\sigma_0}\sqrt{1+k}\right)\|f\|_2
 \lesssim D_a(\lambda)\|f\|_2 .
\]
Indeed, for $2^J\le\lambda^{-1}<2^{J+1}$ the sum up to $J$ is
bounded by $C\lambda 2^{(1-\sigma_0)J}\sqrt{1+J}$ and the remainder
by $C2^{-\sigma_0 J}\sqrt{1+J}$, since $0<\sigma_0<1$. We may first take
finitely many $j$, pass to general $f$ by density and then exhaust
$\mathbb Z$. Since $|\widehat\psi|^2\lesssim e$, Plancherel gives
the same estimate with $Q_{r2^j}^2$ in place of $E_{\lambda 2^j}$
and $D_a(r)$ on the right. Minkowski's inequality now bounds the
middle expression of \eqref{eq:maxerr} by
\[
 C\|f\|_2\int_0^\lambda D_a(r)\,\frac{dr}{r}
 \lesssim_a D_a(\lambda)\|f\|_2 ,
\]
as follows on setting $r=\lambda e^{-v}$. Apply this integral
bound at $\lambda=1$. For almost every $x$, simultaneously for
all $j$, the primitive $\int_0^t Q_{r2^j}^2T_jf(x)\,dr/r$ is absolutely
continuous on $[0,1]$ and vanishes at zero. By \eqref{eq:reproducing}
it agrees with $E_{t2^j}T_jf$ in $L^2$ for each rational $t\in(0,1]$.
Intersect the full-measure sets for these $t$ and all $j$.
Since $t\mapsto p_{t2^j}$ is continuous in $L^2$ for $t>0$,
the identity holds there for every $0<t\le1$. The integral of the absolute
value gives the total variation on
$[0,\lambda]$ and hence bounds the supremum in $\mathcal S_\lambda$.

Restoring the norms gives the strong angular estimate. For
$\|\Lambda\|_{a,\infty}=1$, split at height $b_0=\lambda^{-1/a}$
as in Remark~\ref{rm:weak}. Use $1<r_-<a$ above this height
and $a<r_+<\infty$ below. By subadditivity each part contributes at most
$C B D_r(\lambda)b_0^{1-a/r}\|f\|_2=C B D_a(\lambda)\|f\|_2$
with its respective $r$. This proves \eqref{eq:maxerr}. For fixed
$\Lambda\in L^a$ the fixed-height splitting in
Section~\ref{sec:fixed} gives $o(D_a(\lambda))$ uniformly for $B\le1$.
Together with Section~\ref{sec:lower}, this completes
Theorem~\ref{thm:critical}.

\begin{remark}[Fixed weak $L^q$ kernels]\label{rm:fixed-square}
Let $\Omega\in L^{q,\infty}(\Sn)$ and write
$\Omega_{>K}=\Omega\chi_{\{|\Omega|>K\}}$. For either $X_s=Z_s$ or
$X_s=\mathcal S_s$, we have
\[
 \limsup_{s\downarrow0}\sup_{B\le1}
 \frac{\|X_s\|_{2\to2}}{D_q(s)}\lesssim_q\delta_q(\Omega),
 \qquad
 \delta_q(\Omega)=\lim_{K\to\infty}\|\Omega_{>K}\|_{q,\infty}.
\]
Indeed, apply \eqref{eq:maxerr} at $q$ to $\Omega_{>K}$ and at a
fixed $r>q$ to the bounded part. After division by $D_q(s)$ the
latter contributes at most $C_r K s^{1/q-1/r}$ for $B\le1$.
Let $s\downarrow0$ and then $K\to\infty$.

This upper bound has no converse for general weak $L^q$ kernels
(see Proposition~\ref{prop:equi} below). For the nested bands
$\Omega_{\boldsymbol a}$ and the fixed symbol $A_*$ of
Section~\ref{sec:fixed}, we have, uniformly for $0\le a_i\le1$,
\[
 \liminf_{s\downarrow0}\frac{\|X_s\|_{2\to2}}{D_q(s)}=0,\qquad
 \limsup_{s\downarrow0}\frac{\|X_s\|_{2\to2}}{D_q(s)}
 \asymp \limsup_{i\to\infty}a_i \asymp\delta_q(\Omega_{\boldsymbol a}).
\]
For $K>2\|\sum_{i\le N}a_i\Omega_{m_i}\|_\infty$, geometric growth
of $s_i^{-1/q}$ gives
\[
 \Omega_{\boldsymbol a}\chi_{\{\Omega_{\boldsymbol a}>K\}}
 \le 2\sum_{i>N}a_i\Omega_{m_i}
 \lesssim (\sup_{i>N}a_i)|\theta_n|^{-1/q}.
\]
Letting $K\to\infty$ and then $N\to\infty$ gives
$\delta_q(\Omega_{\boldsymbol a})\lesssim\limsup_i a_i$ since
$|\theta_n|^{-1/q}\in L^{q,\infty}$. Apply the upper bound with
$B\lesssim1$. Conversely, with $r_\pm,\nu$ as in \eqref{eq:off},
the $j=0$ term and \eqref{eq:common-lower} give
$\|X_{s_i}\|_{2\to2}/D_q(s_i)\ge c_*a_i-C2^{-\nu m_i/2}$,
proving the comparisons.

For the liminf, write $s=2^{-k}$ with $k\ge0$ real.
For the $\ell$th band apply \eqref{eq:maxerr} at $r=r_+$ if $k\ge m_\ell$ and at
$r=r_-$ otherwise. As in \eqref{eq:off}, the normalized bound
is $C(s/s_\ell)^{1/q-1/r}\le C2^{-\nu|k-m_\ell|}$. Hence
\[
 \frac{\|\mathcal S_s\|_{2\to2}}{D_q(s)}
 \lesssim\sum_{\ell\ge1}a_\ell 2^{-\nu|k-m_\ell|}.
\]
To pass from finite sums to $\Omega=\Omega_{\boldsymbol a}$, put
$\Omega^{(N)}=\sum_{\ell\le N}a_\ell\Omega_{m_\ell}$.
Subadditivity gives
$|X_s^\Omega f-X_s^{\Omega^{(N)}}f|\le X_s^{\Omega-\Omega^{(N)}}f$,
where superscripts indicate kernels. At fixed $s$, \eqref{eq:maxerr}
bounds the latter operator norm by
$CB D_{r_-}(s)\|\Omega-\Omega^{(N)}\|_{r_-}\to0$.
At $k=(m_i+m_{i+1})/2$, every distance $|k-m_\ell|$ is at least
$m_i/2$ and occurs at most twice. Thus the sum is $O(2^{-\nu m_i/2})$.
Since $Z_s\le\mathcal S_s$, both lower limits vanish.

For $a_i=1$ both normalized norms oscillate. For $a_i=i^{-1/q}$
both unnormalized norms are $o(D_q(s))$, although $\Omega_{\boldsymbol a}\notin L^q$.
Indeed, in the latter case each $\mathcal B_i\setminus\mathcal B_{i+1}$
contributes at least $c/i$ to $\int_{\Sn}|\Omega_{\boldsymbol a}|^q\,d\sigma$.
\end{remark}

\begin{proposition}[Equimeasurable angular kernels]\label{prop:equi}
Let $A_*$ be as in Section~\ref{sec:fixed}, $1<q<\infty$ and
$\rho=1-1/(2q)$. Put $F_n(\lambda)=\lambda^\rho L(\lambda)^{d_n}$,
where $d_2=1$ and $d_n=1/2$ for $n\ge3$. There are equimeasurable,
nonnegative, even kernels $\Omega_{\rm e},\Omega_{\rm d}\in
L^{q,\infty}(\Sn)\setminus L^q(\Sn)$ such that, for $X=Z,\mathcal S$,
as $\lambda\downarrow0$,
\[
 \|X_\lambda^{\Omega_{\rm e},A_*}\|_{2\to2}\asymp D_q(\lambda),\qquad
 \|X_\lambda^{\Omega_{\rm d},A_*}\|_{2\to2}\asymp
 \sup_{B\le1}\|X_\lambda^{\Omega_{\rm d},A}\|_{2\to2}\asymp F_n(\lambda).
\]
For $\Omega_{\rm d}$ the norm is therefore $o(D_q(\lambda))$ and
$O(\lambda^\beta)$ for every $0<\beta<\rho$, but the pure power
$\lambda^\rho$ fails.
\end{proposition}
\begin{proof}
By homogeneity it suffices to prove the upper bounds for $B=1$
and the lower bounds for $A_*$, since $0<\|\nabla A_*\|_{\BMO}<\infty$.
For $\mu=\sigma/\sigma(\Sn)$ let $U(t)=\mu\{|\theta_n|\le t\}$.
Then $U(t)\asymp t$ and $Y=U(|\theta_n|)$ is uniform on $[0,1]$. Set
\[
 \begin{gathered}
 V(y)=\sum_{j\ge1}b_{2j}2^{-j}\quad
 (y=\textstyle\sum_{j\ge1} b_j2^{-j},\ b_j\in\{0,1\}),\\
 g(y)=V(y)^{-1/q},\qquad \Omega_{\rm e}=Y^{-1/q},\quad \Omega_{\rm d}=g(Y).
 \end{gathered}
\]
Use terminating binary expansions where possible and assign zero on
exceptional null sets. Each string of $k$ retained digits has probability
$2^{-k}$, so $V(Y)$ is uniform. Both kernels satisfy \eqref{eq:1.1}
by evenness. Each has $\mu\{\Omega>b\}=b^{-q}$ for $b\ge1$,
so $\delta_q(\Omega)=\sigma(\Sn)^{1/q}$ in Remark~\ref{rm:fixed-square}.

On a base-four cell $J$ of length $4^{-k}$ the first $2k$ bits
are fixed. Hence $V$ is uniform
on a dyadic interval of length $2^{-k}$. Thus
$\int_J g\le4^{-k}2^k\int_0^{2^{-k}}v^{-1/q}\,dv=q'4^{-k\rho}$,
with equality for the first cell. Covering an interval by two comparable
cells and using the first cell for a lower bound gives
$\int_I g\lesssim |I|^\rho$ and $\int_0^r g\asymp r^\rho$.
Write $\Omega_i(\theta)=W_i(\theta_n)$, $\tau_{\rm e}=1/q'$ and
$\tau_{\rm d}=\rho$. Since $U'\asymp1$ up to $U^{-1}(3/4)$ and $g$
is bounded on $[3/4,1)$ (the second bit is one), we obtain
\[
 \int_I W_i(t)\,dt\lesssim |I|^{\tau_i}\quad(I\subset[-1,1]),\qquad
 \int_0^r W_i(t)\,dt\asymp r^{\tau_i}\quad(0<r\le1).
\]

\step{A common lower bound}
Translate $f_m$ of Section~\ref{sec:slab} to $z_l$ with $m_l\ge m$
and use local coordinates. Put $s=2^{-m}$ and $h=T_{\Omega_i,A_*;0}f_m$
in these coordinates. On $J_s$ we have
$\nabla A_*=e_1\mathcal C_m+O_\delta(1)$, as only
$m<k<m+\log_2(32/\delta)$ can add terms in \eqref{eq:symbol-example}.
Thus \eqref{eq:sign} persists for large $m$. For $x'\in X'$ and $x_n$
in the middle quarter of $J_s$, integrate over $0<x_n-y_n<\delta s/8$,
where $\chi_0(y_n/s)=1$. Since $|x'-y'|\asymp1$, the change from
$x_n-y_n$ to $(x_n-y_n)/|x-y|$ has Jacobian comparable to one.
The preceding lower bound and \eqref{eq:large-set} give
$|h(x)|\gtrsim\sqrt m\,s^{\tau_i}$.

For $s\le\lambda\ll1$ integrate $|h(z)|$ over $|z-x|\le2\lambda$.
At fixed $z',y$ the same substitution in $z_n$ bounds the angular
integral by $C\lambda^{\tau_i}$. The $z'$ volume is $O(\lambda^{n-1})$
and the $y$ integral of $(1+|\mathcal C_m(y_1)|)|f_m(y)|$ is
$O(s\sqrt m)$ by \eqref{eq:lacunary}. Hence
$|P_\lambda h(x)|\lesssim\sqrt m\,s\lambda^{\tau_i-1}$.
Choose dyadic $s$ with $K_0s\le\lambda<2K_0s$ for fixed large $K_0$.
Only the test function varies with the scale. Since
$|P_\lambda h|/|h|\lesssim K_0^{\tau_i-1}$, we have
$|E_\lambda h|\ge |h|/2$. The slab has measure
$\asymp s$ and $\|f_m\|_2\asymp\sqrt s$, giving
$\|Z_\lambda^{\Omega_i,A_*}\|_{2\to2}\gtrsim\lambda^{\tau_i}\sqrt{L(\lambda)}$.
For $\Omega_{\rm e}$ use $Z_\lambda\le\mathcal S_\lambda$ and
\eqref{eq:maxerr} for the upper bound.

\step{Directional decay for $\Omega_{\rm d}$}
For $\omega=(\omega',\omega_n)\in\Sn$, $a=|\omega'|$ and $0<r\le1$ we claim
\[
 \int_{|\omega\cdot\theta|\le r}\Omega_{\rm d}(\theta)\,d\sigma(\theta)
 \lesssim \begin{cases}r^\rho,&n=2,\\ r(r+a)^{\rho-1},&n\ge3.\end{cases}
\]
We may assume $r<1/2$. On the circle use the interval bound away
from the poles and boundedness near them. For $n\ge3$ and $a\le r$,
the belt lies in $|\theta_n|\lesssim r$, giving the claim. If $a>r$,
slice at $v=\omega\cdot\theta$, $|v|\le r$. Then
$\theta_n=v\omega_n+a\sqrt{1-v^2}\,u$, where the conditional density
of $u$ is proportional to $(1-u^2)^{(n-4)/2}$ on $(-1,1)$.
On $1-|u|\asymp2^{-\ell}$ this density is $O(2^{\ell/2})$ even for $n=3$.
Changing variables to $\theta_n$ and using the interval bound for $W_{\rm d}$
gives $O(2^{\ell/2}a^{-1}(a2^{-\ell})^\rho)$ on this layer.
Since $\rho>1/2$, summation in $\ell$ gives $O(a^{\rho-1})$.
Integration in $v$ contributes the factor $O(r)$. The directional moment
with $|\theta_n|^{-\rho}$ diverges by the lower mass bound
(cf.~\cite[(1.5)]{DanQinXue2026} for a related bilinear condition).

For $\Omega_{\rm d}$ write $\mathfrak m=(\widehat\kappa_{k,0})_{k=1}^n$. On $H\le|\xi|<2H$, $H\ge1$,
take $\omega=\xi/|\xi|$. By rapid decay of the Fourier transforms of
$\varphi(u)/u^2$ and $w_0(u)=\varphi(u)/u$, each term on the left
below is at most a constant times the integral of $(1+H|\omega\cdot\theta|)^{-3}$
against $\Omega_{\rm d}\,d\sigma$. Summing belts of widths $2^\ell/H$ gives
\[
 |\widehat v_0(\xi)|+|\mathfrak m(\xi)|+H|\omega\cdot \mathfrak m(\xi)|
 \lesssim H^{-\rho}
 \begin{cases}
  1,&n=2,\\
  (1+H|\omega'|)^{\rho-1},&n\ge3 .
 \end{cases}
\]
Here the extra $H|\omega\cdot\theta|$ costs one radial derivative.

\step{From a frequency annulus to the square function}
Rescale to $j=0$ as in Section~\ref{sec:single}. Multiplying the last
estimate by $\min(1,sH)$ gives a gain of $s^\rho$ for $Q_s$ and
translation differences of length at most $s$. For $Q_s$ the same holds with
$\psi$ replaced by any fixed derivative. Thus Morrey's inequality with exponent
$n/(1-\rho)$ and the same rescaled Sobolev estimate handle $a_I$
and $d_I-d_{I,s}$. For $n=2$ use $\|\chi_{5I}d_{I,s}\|_\infty
\lesssim L(s)$ by comparing means. For $n\ge3$ put
$\mathbf Z=\chi_{5I}d_{I,s}/\sqrt{L(s)}$, recalling that $B=1$.
We use \eqref{eq:product-tail} and \eqref{eq:tangential} from the proof
of Proposition~\ref{prop:shell}. Both rely on \eqref{eq:directional}
and require no $L^q$ bound on $\Omega_{\rm d}$.

On $H\le|\xi|<2H$, $H\ge2$, assign $\omega$ to a nearest point $\nu$
of a maximal $H^{-1}$-separated set on $\Sn$. Since $|\omega-\nu|\le H^{-1}$,
we have $|\nu\cdot\mathfrak m|\lesssim H^{-1-\rho}$ and
$1+H|\omega'|\asymp1+H|\nu'|$. Sum the parallel pieces first and apply
\eqref{eq:product-tail} in the coordinate directions at threshold zero,
at a cost of $O(H)$. Let $f_H$ be the projection onto this annulus
and $Y_\nu$ the tangential part of $\mathcal A_{\Omega_{\rm d}}Q_s f_H$
in the cell of $\nu$. Group the cells by $1+H|\nu'|\asymp2^\ell$.
Each group has at most $C2^{\ell(n-1)}$ centers, all in two polar caps
of radius $O(2^\ell/H)$. The Fourier transforms of the $Y_\nu$ are
supported on pairwise disjoint sets up to null sets, with
$|P_{\nu^\perp}\xi|\le 2$ on the cell of $\nu$. Using orthogonality before multiplication
by $\mathbf Z$ and applying \eqref{eq:tangential} to each group gives
\[
 \left\|\mathbf Z\cdot\sum_{\nu\ {\rm in\ group}\ \ell}Y_\nu\right\|_2
 \lesssim (1+\ell)^{n+1/2}2^{-\ell(1-\rho)}
           H^{-\rho}\min(1,sH)\|f_H\|_2 .
\]
The series in $\ell$ converges since $1-\rho=1/(2q)>0$.
For $n\ge3$ the low frequencies cost $O(s)$ by \eqref{eq:product-tail}.
For dyadic $H$ we have
$s+\sum_{H\ge2}H^{-\rho}\min(1,sH)\lesssim s^\rho$.
Restoring $\sqrt{L(s)}$ for $n\ge3$ and using the full $L(s)$ for
$n=2$ proves \eqref{eq:local-vector} with $F_n(s)$ in place of
$\|\Gamma\|_q D_q(s)$ for $\Gamma=\pm\Omega_{\rm d}$.
Rescaling and using duality for $T_j$ and \eqref{eq:gradient-split}
for the corrected adjoint, we obtain $\|Q_sT_j\|_{2\to2}+\|G_{s,j}\|_{2\to2}\lesssim F_n(\lambda)$
at $s=\lambda2^j$.

In \eqref{eq:highmax} the squared multipliers acting on the common
field sum at each frequency to $O(\lambda^{2\rho})$ by the three
geometric sums there with $\sigma_0=\rho$. For $t\le s$,
$F_n(2^{-j}t)\le F_n(\lambda)(t/s)^\rho(1+\log(s/t))^{d_n}
\lesssim F_n(\lambda)(t/s)^{\rho/2}$. For $t\ge s$ the multiplier
bound gives $\lambda^\rho(s/t)^{1-\rho}$. The three integrals are
therefore bounded in $L^2$ by
\[
 C F_n(\lambda)\int_0^\infty
 \min\{(t/s)^{\rho/2},(s/t)^{1-\rho}\}\|Q_t f\|_2\,\frac{dt}t .
\]
The scale kernel has bounded integral in $dt/t$ and bounded sum over
$s=\lambda2^j$, giving \eqref{eq:hh} with $F_n$ by Schur's test.
In \eqref{eq:outband} at
$u=2^{j-k}$ use this for $E_u$, the square sum for $P_u-C_u$ with
$\int_0^u F_n(2^{-j}t)\,dt/t\lesssim F_n(2^{-k})$, and
\eqref{eq:lowhigh}--\eqref{eq:local-sup} for $C_u$, at cost
$O(2^{-k}+2^{-k\rho})$. Estimate \eqref{eq:lowest} is unchanged since
$\Omega_{\rm d}\in L^\alpha$ for $1<\alpha<\min(2,q)$.
Summing the output bands at fixed $\lambda$ and splitting at
$2^k\asymp1/\lambda$ gives
\[
 \bigg(\sum_j\|E_{\lambda2^j}T_jf\|_2^2\bigg)^{1/2}
 \lesssim\bigg(\lambda^{2K}+\sum_{k\ge0}\min(1,\lambda2^k)F_n(2^{-k})\bigg)
 \|f\|_2\lesssim F_n(\lambda)\|f\|_2 .
\]
Since $|\widehat\psi|^2\lesssim e$, Plancherel gives the same bound
for $Q_{r2^j}^2T_jf$ with $F_n(r)$ on the right. As in the proof of
\eqref{eq:maxerr}, Minkowski's inequality now gives
$\|\mathcal S_\lambda f\|_2\lesssim\|f\|_2\int_0^\lambda F_n(r)\,dr/r
\lesssim F_n(\lambda)\|f\|_2$ by setting $r=\lambda e^{-v}$.
This proves the upper bound in every dimension and completes the case $n\ge3$.

\step{The additional logarithmic loss in dimension two}
We construct disjoint windows on which the first multiplier component
has a common nonzero limiting profile. Choose $H=4^N$ with $1\le\lambda H<4$, $M=m_i\in(N/4,N/2]$,
$D=\lfloor M/8\rfloor$ and $\mathcal J=\{d\in\mathbb Z:D<d,\ 2d+1\le M\}$.
Consider the centers
\[
 \mathcal P=\{2\cdot4^D+\textstyle\sum_{d\in\mathcal J}\epsilon_d\,2\cdot4^d:
 \epsilon_d\in\{0,1\}\}.
\]
For $0<z<4^k$ set $G(z)=2^{-k/q}g(z/4^k)$, independent of the integer $k\ge0$
since $V(y/4)=V(y)/2$. Set $G=0$ on $(-\infty,0]$.
Each $\ell\in\mathcal P$ has only digits 0 and 2 in base four. Since $V$
retains the low bit of each digit, for a.e.\ $0<z<4^D$ we have
\[
 V((\ell+z)/H)=2^{-(N-D)}V(z/4^D),\qquad
 H^{\rho-1}g((\ell+z)/H)=G(z).
\]
For $-4^D<z<0$ borrowing changes the digit at $4^D$ from 2 to 1.
Thus $V((\ell+z)/H)\ge2^{-(N-D)}$ and the rescaled density is at most
$2^{-D/q}$, uniformly in $\ell$.

Let $\mathcal K(t)=\widehat w_0(t)-\widehat w_0(-t)$. For
$\xi=(-\ell+b,2H/\pi+\zeta)$, as $N\to\infty$ we have, uniformly for
$\ell\in\mathcal P$, $b$ in compact sets and $|\zeta|\le2^M$,
\[
 H^\rho \mathfrak m_1(\xi)\longrightarrow F(b)=\frac{\pi}{2}\int_0^\infty G(z)\mathcal K(b+z)\,dz.
\]
Indeed, pair antipodes and parametrize the right semicircle by the angle
$\alpha=\pi u/(2H)$, $|u|\le H$. Then $Y=|u|/H$ and the left side is
\[
 \frac\pi2\int_{-H}^H H^{\rho-1}g(|u|/H)\cos\alpha\,
 \mathcal K(\Phi(u))\,du,\qquad \Phi(u)=\xi_1\cos\alpha+\xi_2\sin\alpha .
\]
For bounded $z$, $\Phi(\ell+z)=b+z+O(2^{3M}/H^2+2^{2M}/H)=b+z+o(1)$
since $\ell\lesssim2^M\le H^{1/4}$. Write
$\Phi(u)=|\xi|\sin(\pi(u-u_0)/(2H))$, where
$u_0=(2H/\pi)\arctan((\ell-b)/(2H/\pi+\zeta))=\ell-b+o(1)$.
Since $u_0=o(H)$ uniformly, the argument of the sine has modulus at most
$3\pi/4$ for $|u|\le H$ and large $N$. Thus $|\Phi(u)|\gtrsim|u-u_0|$.
The interval bound for $g$ gives mass $O(r^\rho)$ on every
interval of length $r$ for both $G(z)$ and $H^{\rho-1}g(|u|/H)$
on their respective domains.
For $R>2|b|+4$ the two tails $|u-\ell|>R$ and $z>R$ are therefore
bounded by $C\sum_{j\ge0}(2^jR)^{\rho-3}\lesssim R^{\rho-3}$
since $\mathcal K$ is Schwartz. On $|u-\ell|\le R$ the
digit estimates give convergence on the right of $\ell$ and a
vanishing contribution on the left. This proves the uniform limit
and continuity of $F$.

Suppose $F\equiv0$. Taking Fourier transforms in tempered distributions
gives $[w_0(-t)-w_0(t)]\widehat G(-t)=0$. Since $w_0$ is nonzero and
supported in $(1/4,1)$, $\widehat G$ vanishes on some open interval.
The mass bound and $\rho<1$ give $G(x)/(1+x)\in L^1(0,\infty)$.
Thus $W(z)=\int_0^\infty e^{-2\pi ixz}\frac{G(x)}{1+x}\,dx$ is holomorphic
in the lower half-plane and continuous up to the real axis. On the interval where
$\widehat G$ vanishes,
$W'=2\pi i(W-\widehat G)=2\pi iW$ in distributions. Thus
$(e^{-2\pi it}W(t))'=0$, and continuity gives $W(t)=ce^{2\pi it}$ there.
The difference $W(z)-ce^{2\pi iz}$ has zero boundary values there.
Schwarz reflection and the identity theorem give $W(z)=ce^{2\pi iz}$
throughout the lower half-plane, contradicting $0<W(-iy)\to0$ as $y\to\infty$.

Choose an open interval $I$ of length less than $1/4$ with
$\inf_{\overline I}|F|>0$. Uniform convergence gives
$|\mathfrak m_1(\xi)|\gtrsim H^{-\rho}$ for all large $N$ throughout
\[
 \mathcal E=\bigcup_{\ell\in\mathcal P}
 (-\ell+I)\times[2H/\pi-2^M,\,2H/\pi+2^M].
\]
Distinct indices in $\mathcal P$ differ by at least $2\cdot4^{D+1}$,
although all directions $\xi/|\xi|$ for $\xi\in\mathcal E$ lie within
$O(2^M/H)$ of $e_2$.

In coordinates centered at $z_i$ put $s=2^{-M}$. Choose unit $L^2$
functions $u,v$ with $0\le\widehat u\in C_c^\infty(I)$,
$v\in C_c^\infty((-1,1))$, $\int v\ne0$, and take
\[
 f(y)=|\mathcal P|^{-1/2}u(y_1)\sum_{\ell\in\mathcal P}e^{-2\pi i \ell y_1}
 \,s^{-1/2}v(y_2/s)e^{2\pi i(2H/\pi)y_2}.
\]
The horizontal windows are disjoint, so $\|f\|_2=1$.
Only the $i$th translate contributes on the support of $f$, where
$|y_2|\le s$ gives $\nabla A_*(y)=e_1\mathcal C_M(y_1)$ by
\eqref{eq:symbol-example}. For $\xi=(-\ell+b,2H/\pi+\zeta)\in\mathcal E$ we have
\[
 \widehat f(\xi)=|\mathcal P|^{-1/2}\widehat u(b)s^{1/2}\widehat v(s\zeta),
 \qquad \int_{\mathcal E}|\widehat f|^2=\int_{-1}^1|\widehat v(t)|^2\,dt>0 .
\]
To see how the windows interact, write
\[
 \widehat{\mathcal C_M f}(\xi)=\frac12\sum_{k=1}^M
 \big[\widehat f(\xi-2^k e_1)+\widehat f(\xi+2^k e_1)\big].
\]
Flipping the digit indexed by $d\in\mathcal J$ changes $\ell$ by
$\pm2^{2d+1}$. Since $2d+1\le M$, the term with $k=2d+1$
contributes a copy of $\widehat f(\xi)$ with coefficient $1/2$.
The shifts are integers. Since $\mathcal P\subset\mathbb Z$ and $|I|<1/4$,
every nonzero contribution has the same horizontal offset $b$ and vertical
factor $\widehat v(s\zeta)$. Hence
$|\widehat{\mathcal C_M f}|\ge\frac12|\mathcal J|\,|\widehat f|$
on $\mathcal E$.
Since $|\mathcal J|\asymp M$, we have
\[
 \|\chi_{\mathcal E}\mathfrak m_1\widehat{\mathcal C_M f}\|_2\gtrsim MH^{-\rho},
 \qquad T_0f=A_*V_0f-V_0(A_*f)-S_{1,0}(\mathcal C_M f).
\]
No sign condition on $\mathfrak m_1$ is needed. On $\mathcal E$ we have
$|\xi|\asymp H$, so $\|\chi_{\mathcal E}\widehat{V_0(A_*f)}\|_2
\lesssim H^{-\rho}\|A_*\|_\infty$. For $A_*V_0f$ we estimate $V_0f$
on all frequencies. On $|\xi|\ge H/4$ use $|\widehat v_0|\lesssim H^{-\rho}$.
On $|\xi|<H/4$ we have $s|\xi_2-2H/\pi|\gtrsim Hs$, so rapid decay
of $\widehat v$ bounds the $L^2$ tail of $\widehat f$ by
$O((Hs)^{-2})=O(H^{-3/2})$ since $2^M\le H^{1/4}$. Thus $\|A_*V_0f\|_2\lesssim H^{-\rho}$.
Since $e(\lambda\xi)\gtrsim1$ on $\mathcal E$, we obtain
$\|Z_\lambda^{\Omega_{\rm d},A_*}\|_{2\to2}\ge\|E_\lambda T_0 f\|_2
\gtrsim MH^{-\rho}\asymp\lambda^\rho L(\lambda)$, as claimed.
\end{proof}

\subsection{From the error estimate to sharp truncations}

Here $T_j=T_{\Lambda,A;j}$, and $Z_\lambda$ and $\mathcal S_\lambda$
refer to the same data $(\Lambda,A)$. For $\Lambda$ satisfying
\eqref{eq:1.1}, we prove in both cases of \eqref{eq:bases} that
\begin{equation}\label{eq:maxbases}
 \|T^\#_{\Lambda,A}f\|_{L^d(U)}
 \lesssim B C_\Lambda \|f\|_{L^d(U)}.
\end{equation}
For $f\in C_c^\infty$, Section~\ref{sec:limit} and Fatou's lemma give
\[
 \|T_{\Lambda,A}f\|_{L^d(U)}
 \le \liminf_{m\to\infty}\|T_{\Lambda,A}^{-m,m}f\|_{L^d(U)}
 \lesssim B C_\Lambda\|f\|_{L^d(U)} .
\]
Thus both bounds extend from finite sums to the full operator by density.

Let $\mathcal A f$ be the supremum over $R>0$ of the integral of
$|K_{\Lambda,A}(x,y)f(y)|$ on $R/4<|x-y|\le R$.
The proof of \eqref{eq:annular-majorant} gives the bounds in \eqref{eq:maxbases}
for $\mathcal A$, without any moment condition. For $U=1$ use
$1<\alpha<\min(d,a,2)$ and the one-dimensional maximal inequality
at $d/\alpha$ inside the angular integral. In the weighted case use
$\mathcal A f\lesssim B\|\Lambda\|_\infty \mathsf M_\alpha f$ with
$1<\alpha<\min(d,2)$ and $U\in A_{d/\alpha}$.

The bound $Z_\lambda f\lesssim\mathcal A f+\mathsf M(\mathcal A f)$
is uniform in $\lambda$. In fact, for some $\delta>0$,
\begin{equation}\label{eq:Zweighted}
 \|Z_\lambda f\|_{L^d(U)}
 \lesssim B C_\Lambda\lambda^\delta\|f\|_{L^d(U)}
\end{equation}
in both cases of \eqref{eq:maxbases}. For $U=1$, the $L^2$ decay
follows from $Z_\lambda\le\mathcal S_\lambda$ and \eqref{eq:maxerr}.
If $d\ne2$, interpolate with the uniform unweighted bound at an exponent
on the other side of $d$ from $2$. For bounded $\Lambda$, reverse
H\"older for $U$ and $U^{1-d'}$ gives $U^{1+\epsilon}\in A_d$ for some
$\epsilon>0$. At exponent $d$, interpolate the unweighted decay
(take $a=2$) with the uniform bound for $U^{1+\epsilon}$, assigning
the latter parameter $1/(1+\epsilon)$. For suprema, interpolate measurable selections from finite families
of linear operators, uniformly in the choice and family size, then
use monotone convergence. For each selection, simultaneous approximation
by test functions identifies the extensions on the intersection.

For $f\in C_c^\infty$ write $F_k^+=\sum_{j\ge k}T_jf$ and
$F_k^-=T_{\Lambda,A}f-F_k^+$. The sum defining $F_k^+$ is locally finite.
Since $P_{2^k}+E_{2^k}=\mathrm{Id}$, we have
\begin{equation}\label{eq:tailcompare}
 F_k^+=P_{2^k} T_{\Lambda,A}f-P_{2^k} F_k^-+
     \sum_{\ell\ge0} E_{2^k} T_{k+\ell}f .
\end{equation}
The first term is controlled by $C\mathsf M(T_{\Lambda,A}f)$. To estimate
the second, choose $1<e<d$ with $U\in A_{d/e}$.
By Section~\ref{sec:limit}, $T_{\Lambda,A}^{N,k-1}f\to F_k^-$ a.e. as
$N\to-\infty$. For $y\in B(x,2^{k+1})$ the short kernels vanish unless
$|y-z|\le 2^{k-1}$. We may thus multiply $f$ by a smooth cutoff equal
to one on $B(x,3\cdot2^k)$ and supported in $B(x,2^{k+2})$.
The unweighted $L^e$ bound for these finite sums and Fatou's lemma give
\[
 |P_{2^k} F_k^-(x)|\lesssim
 \left(2^{-kn}\int_{B(x,2^{k+1})}|F_k^-(y)|^e\,dy\right)^{1/e}
 \lesssim B C_\Lambda \mathsf M_e f(x).
\]
In \eqref{eq:tailcompare} the last sum is bounded by
$\sum_{\ell\ge0} Z_{2^{-\ell}} f$, summable in $L^d(U)$ by
\eqref{eq:Zweighted}. Finally, for $2^{k-1}<\rho\le 2^k$, the cutoff
$1-L_{k-1}$ of $F_k^+$ differs from $\chi_{(\rho,\infty)}$ only on
$[2^{k-2},2^k]$. Thus
\[
 T^\#_{\Lambda,A} f\le 2\sup_k |F_k^+|+2\mathcal A f .
\]
This proves \eqref{eq:maxbases}. Only summability in \eqref{eq:Zweighted}
is needed here. The sharp rate in \eqref{eq:maxerr} concerns the averaging error.

\subsection{Weighted bounds and convergence}

First fix a measurable choice $x\mapsto(\rho(x),L(x))$ from a
finite list of rational pairs $0<\rho<L$. With this choice fixed,
the truncated integral is linear in $f$ and $\Lambda$ separately and
satisfies \eqref{eq:bases} uniformly by \eqref{eq:maxbases}. Use the same
selection for every angular piece in Lemma~\ref{lm:transfer}. After summation,
choose at each $x$ the first pair maximizing $|T_{\rho,L}f(x)|$ for $\Omega$
and $f$. This gives \eqref{eq:maximal} for the finite maximum.

For $\mathcal A$, use the kernel
$\Lambda(x-y)|R_A(x,y)|/|x-y|^{n+1}$ on the selected shells.
Apply Lemma~\ref{lm:transfer} without moment correction, then set
$\Lambda=|\Omega|$ and use $|f|$ as input. For test functions,
H\"older's inequality gives absolute integrability on compact annuli
and hence continuity in the radii. Rational radii therefore suffice,
and monotone convergence gives both maximal bounds. Decomposing the ball into shells of outer
radii $2^{-i}R$ gives
$\mathcal M_{\Omega,A} f\le\sum_{i\ge0}2^{-in}\mathcal A f$.

For $f\in L^p(w)$ choose test functions $f_i\to f$ in norm and
almost everywhere. Fatou's lemma for the positive integrals gives
the bound for $\mathcal A f$, hence absolute integrability on all
compact annuli for almost every $x$. A finite covering gives
$|T_{\rho,L}(f-f_i)|\le C_{\rho,L}\mathcal A(f-f_i)$.
Pass to a subsequence with $\mathcal A(f-f_i)\to0$ almost everywhere
and apply Fatou's lemma to the supremum to obtain \eqref{eq:maximal}.

\step{Convergence of the integrals}
For each $f\in L^p(w)$ we verify absolute convergence at infinity
for almost every $x$.
Take $r=1+(p-1)h/k$ and $U=w^h$ as in
Lemma~\ref{lm:transfer}. The interpolation for $\mathcal A$ uses
only $U\in A_r$ at these parameters. We can therefore introduce a small amount of decay by replacing
$w$ with $w_\epsilon=w(1+|x|)^{-\epsilon}$, provided
$w_\epsilon^h\in A_r$.
Indeed $U^{1+\delta}\in A_r$ for some $\delta>0$, and
$w_\epsilon^h$ is the geometric mean with exponents
$1/(1+\delta),\delta/(1+\delta)$ of $U^{1+\delta}$ and
$(1+|x|)^{-\epsilon h(1+\delta)/\delta}$, both in $A_r$ when
$0<\epsilon<n\delta/[h(1+\delta)]$.
On any fixed ball, for large $j$, the absolute integral over
$2^{j-1}<|x-y|\le 2^j$ is at most
$\mathcal A(f\chi_{\{|y|\ge2^{j-2}\}})(x)$.
Its $L^p(w_\epsilon)$ norm on that ball is at most
$C2^{-j\epsilon/p}B\|\Omega\|_{q,\infty}\|f\|_{\Lpw}$. Summation
and exhaustion by countably many balls prove the assertion. Writing
$T^\rho_{\Omega,A}f=\lim_{L\to\infty}T_{\rho,L}f$, we get a.e.
\[
 \sup_{\rho>0}|T^\rho_{\Omega,A}f|\le T^\#_{\Omega,A} f
 \le 2\sup_{\rho>0}|T^\rho_{\Omega,A}f|
\]
by passing to the limit and by subtracting two tails.
For test functions the two-parameter limit
follows from Section~\ref{sec:limit} and compact support. For general $f$, the limiting oscillation is
bounded by $2T^\#_{\Omega,A}(f-g)$ for each smooth compactly supported
$g$. Density and \eqref{eq:maximal} give zero oscillation almost
everywhere. Dominated convergence gives norm convergence and identifies
the limit with the bounded extension. Finally, for $D>2^M$,
\[
 T_{\Omega,A}^{N,M} f=\int_0^D \Phi_{N,M}'(\rho) T_{\rho,D} f\,d\rho,
 \qquad
 \sup_{N\le M}|T_{\Omega,A}^{N,M} f|
 \le 2\|L_0'\|_1 T^\#_{\Omega,A} f
\]
by Fubini and the variation bound in Section~2.

This completes the proof of Theorem~\ref{thm:max}.

\step{An equivalent weight condition}
We verify the converse of the weight calculation in
Lemma~\ref{lm:transfer}. Fix finite $h,k>1$ and set $r=1+(p-1)h/k$. Since $(w^h)^{1-r'}=v^k$,
the condition $w^h\in A_r$ gives
\[
 (m_I w^h)^{1/h}(m_I v^k)^{(p-1)/k}\le [w^h]_{A_r}^{1/h}.
\]
By Jensen's inequality each factor dominates its counterpart in
$(m_I w)(m_I v)^{p-1}\ge1$. Both ratios are therefore bounded, so
$w\in A_p\cap RH_h$ and $v\in RH_k$. Reverse H\"older inequalities for
$w^h$ and $v^k$ allow us to increase $h,k$ by a common factor
$1+\epsilon$ without changing $r$. Thus if the two reverse H\"older inequalities hold at finite
$h,k>1$ with $1/(ph)+1/(p'k)=1/q'$, the larger exponents
satisfy \eqref{eq:RHpair}.
In particular, if $w^{q'}\in A_p$, take $h=k=q'$ and $r=p$
before increasing both exponents. This proves the inclusion stated after Theorem~\ref{thm:max}.

\subsection{Sharpness of the joint weight condition}\label{sec:threshold}\leavevmode\nopagebreak

\step{Computing the indices in Theorem~\ref{thm:threshold}}
We return to the notation of Theorem~\ref{thm:threshold}.
Put $w=w_\gamma$, $v=w^{-1/(p-1)}$ and fix $z\in\R$ with
$\min_t z\gamma(t)>-1$.
For a cube $I$ of side $l<1/4$ whose center has first and last
coordinates $a,b$, respectively,
\begin{equation}\label{eq:freeze}
 m_I w^z\asymp\max\{l,d(b)\}^{z\gamma(a)} .
\end{equation}
The constants are uniform in $I$ but may depend on $z$, the range of
$\gamma$ and its Lipschitz constant. For $d(b)\ge2l$, $d(x_n)\asymp d(b)$
and $|z(\gamma(x_1)-\gamma(a))\log d(b)|\lesssim l|\log l|\lesssim1$,
so we can freeze $\gamma$ at $a$.
Otherwise set $t=(x_n-100j)/l$ at the nearest zero. The normal
average is $l^{z\gamma(x_1)}\int_J |t|^{z\gamma(x_1)}\,dt$ on a unit
interval $J\subset[-3,3]$. The integral is comparable to one since
the exponents lie in a compact subset of $(-1,\infty)$. Freeze
$\gamma$ as above. For $l\ge1/4$, partition the normal interval
into pieces of length in $[1/4,1/2]$. For each fixed $x_1$ the average on each
piece is comparable to one uniformly, since $z\gamma(x_1)$ stays
in a compact subset of $(-1,\infty)$ and the zeros are 100 apart.
Both arguments apply unchanged to $d_\pm$.

For $z=1,-1/(p-1)$ the powers cancel in the $A_p$ product.
Taking $z=h,-k/(p-1)$ gives $w\in RH_h$ for $\alpha h<1$ and
$v\in RH_k$ for $\beta k<p-1$. At equality the normal integral
contains $\int_0^\epsilon dt/t$ in the corresponding constant region. Hence
\[
 h_*(w)=1/\alpha,\qquad h_*(v)=(p-1)/\beta,\qquad
 \mathfrak e_p(w)=(\alpha+\beta)/p .
\]
This holds also for $w_\pm$ since each singular layer meets both
constant regions. Below the threshold apply Theorem~\ref{thm:max},
taking $N=M=0$ for the smooth annulus.

\step{Strict inclusion for each pair of exponents}
Fix $1<p,q<\infty$. In the family $w=w_\gamma$ take
\[
 \beta=\frac{p-1}{q'},\qquad \alpha=\frac1{q'}-\delta_0,\qquad
 0<\delta_0<\min\left\{\frac1{q'},\frac{p-1}{q}\right\}.
\]
Then $\mathfrak e_p(w)=1/q'-\delta_0/p$. Explicitly, take
$1/h=\alpha+\delta_0/4$ and $1/k=(\beta+\delta_0/4)/(p-1)$.
Both lie in $(0,1)$, with $\alpha h<1$ and $\beta k<p-1$, and
$1/(ph)+1/(p'k)=1/q'-\delta_0/(2p)$. Thus \eqref{eq:RHpair} holds.

Choose small cubes $I_-,I_+$ centered on $x_n=0$ and contained in
$x_1<r_0/4$ and $x_1>3r_0/4$, respectively. On $I_-$ we have
$w=|x_n|^\beta$ a.e. For $p>q'$, local integrability of
$w^{-1/(p/q'-1)}$ would require $\beta<p/q'-1$, whereas
$\beta-(p/q'-1)=1/q$. At $p=q'$ the essential infimum of $w$
on $I_-$ is zero, excluding $A_1$. For $p<q'$ case~{\rm(i)} is unavailable.

On $I_+$ we have $v=|x_n|^{\alpha/(p-1)}$ a.e. For $p<q$, membership
in $A_{p'/q'}$ would require $\alpha<(p-1)(p'/q'-1)=1-p/q$,
whereas $\alpha-(1-p/q)=(p-1)/q-\delta_0>0$. At $p=q$ the dual
weight fails $A_1$, and for $p>q$ case~{\rm(ii)} is unavailable.
Finally, $(w^{q'})^{1-p'}=v^{q'}=|x_n|^{-1}$ a.e. on $I_-$.
Since $v^{q'}$ is not locally integrable, $w^{q'}\notin A_p$.

As a separate example, take $p=q=2$, $\alpha=1/8$ and $\beta=5/8$.
Then $h=6$ and $k=3/2$ give $1/(ph)+1/(p'k)=5/12<1/2$ in
\eqref{eq:RHpair}. Neither $w$ nor $v$ belongs to $A_1$, since each
has essential infimum zero on one of the two cubes. Also
$w^{-2}=|x_n|^{-5/4}$ a.e. on $I_-$, so $w^2\notin A_2$.

\step{A fixed pair and separated tests}
Take $\Omega=\Omega_{\boldsymbol a}$ with $a_i=i^{-2}$ and $A=A_*$
from Section~\ref{sec:fixed}. Then $\Omega$ is nonnegative, even and
in $L^{q,1}$ by \eqref{eq:lor-band}, while $A$ is smooth and bounded
with $\nabla A\in\BMO$. For $z_i=100i e_n$ let
$f^{[i]}(x)=f_{m_i}(x-z_i)$ with $f_{m_i}$ from Section~\ref{sec:slab}.
Put $X_i=X'\times(100i+J_{s_i})$, $Y_i=Y'\times(100i+J_{s_i})$.
Fix a large $i$. For $x\in X_i$ and $y\in\operatorname{supp}f^{[i]}$,
only $A_{m_i}(\cdot-z_i)$ contributes. For $y_n\ne x_n$ we have
$\Omega(x-y)\ge i^{-2}s_i^{-1/q}$, and all band contributions have
the same sign by \eqref{eq:sign}. Since $1/4<|x-y|<1$, truncating to this interval
preserves the full integral on $X_i$. Using the $i$th band as in
\eqref{eq:slab-lower}, with $\varphi(|x-y|)\ge c_0$ for the smooth annulus
and radius one for $\mathcal M_{\Omega,A}$, we obtain for each $S$ in
Theorem~\ref{thm:threshold}
\[
 |Sf^{[i]}(x)|\gtrsim i^{-2}\sqrt{m_i}\,s_i^{1/q'}
 \quad\text{for a.e. }x\in X_i .
\]
Both slabs have measure comparable to $s_i$, and
$d(x_n)=d_+(x_n)\asymp s_i$ on $X_i\cup Y_i$. For either $w=w_\gamma$ or $w=w_+$ we have
$\|f^{[i]}\|_{L^p(w)}\lesssim s_i^{(1+\beta)/p}$ since $|f^{[i]}|\le1$ and
$w\asymp s_i^\beta$ on $Y_i$. On $X_i$, $w\asymp s_i^{-\alpha}$,
so the lower bound acquires the factor $s_i^{(1-\alpha)/p}$.
Consequently
\begin{equation}\label{eq:weightlower}
 \frac{\|Sf^{[i]}\|_{L^p(w)}}{\|f^{[i]}\|_{L^p(w)}}
 \gtrsim i^{-2}2^{i/2}\,s_i^{1/q'-(\alpha+\beta)/p}
 \longrightarrow\infty\qquad(\alpha+\beta\ge p/q').
\end{equation}
At equality the factor $i^{-2}2^{i/2}$ alone diverges. In particular,
$\alpha=1/q'$ and $\beta=(p-1)/q'$ give $h_*(w)=h_*(v)=q'$,
with neither supremum attained.

\step{The reflected weight}
The reflection $x_n\mapsto-x_n$ sends $w_+$ to $w_-$ and maps
axis-parallel cubes to axis-parallel cubes. It therefore preserves
the $A_r$ and reverse H\"older characteristics of both the weight
and its dual. We keep $\Omega$ and $A$ fixed. On $x_n>0$ we have
$w_-=1$, so Theorem~\ref{thm:max} controls interactions within that
half-space. On $x_n<0$ the corresponding term vanishes since $A=\nabla A=0$.

For opposite signs write the normal coordinates as $t,-r$, with
$t,r>0$. By \eqref{eq:symbol-example} a nonzero remainder requires
$t\ge100-16=84$. Put $G(t)=1+\log(1/d_+(t))$ a.e. In the $i$th slab
only terms with $2^k|t-100i|<32$ contribute. Each has bounded gradient,
so $\sup_{x'}|\nabla A(x',t)|\lesssim G(t)$. Since $A$ is bounded,
\[
 \frac{|R_A(x,y)|}{|x-y|}\lesssim
 \begin{cases}
  1,& x_n=t,\ y_n=-r,\\
  G(t),&x_n=-r,\ y_n=t .
 \end{cases}
\]
All four cross terms are controlled by the absolute kernel
$|\Omega(x-y)R_A(x,y)|/|x-y|^{n+1}$, since
$\rho^{-n}\le|x-y|^{-n}$ inside a ball of radius $\rho$.
For $h\ne0$ radial projection of $(z',h)$ onto the hemisphere
has Jacobian $|h|/(|z'|^2+h^2)^{n/2}$. Hence
\[
 \int_{\R^{n-1}}\frac{|\Omega(z',h)|}{(|z'|^2+h^2)^{n/2}}\,dz'
 =\frac1{|h|}\int_{\theta_n h>0}|\Omega(\theta)|\,d\sigma(\theta).
\]
Thus Young's inequality in $x'$ adds a factor $\|\Omega\|_1/(t+r)$ to the remainder bound.

For $I_k=[k,k+1)$, $k=0,1,\ldots$, the separation of the zeros and
$\alpha<1$, $\beta<p-1$ imply
\[
 \sup_k\int_{I_k}\big(d_+^{-\alpha}+d_+^{-\beta/(p-1)}+G^{p'}\big)\,dt
 <\infty .
\]
For each direction of interaction let $a_k$ and $b_l$ be the $L^p(w_-)$ norms
of the input and the absolute output on the respective half-space strips
$|y_n|\in I_k$ and $|x_n|\in I_l$. Put
$F_\pm(t)=\|f(\cdot,\pm t)\|_{L^p(\R^{n-1})}$.
For negative input use $w_-(y',-r)\ge d_+(r)^\beta$ to get
\[
 \int_{I_k} F_-(r)\,dr
 \le\left(\int_{I_k} F_-^p d_+^\beta\right)^{1/p}
     \left(\int_{I_k}d_+^{-\beta/(p-1)}\right)^{1/p'}\lesssim a_k .
\]
For positive input, $\int_{I_k}GF_+\le\|G\|_{L^{p'}(I_k)}a_k\lesssim a_k$.
On the negative output strip use
$w_-(x',-r)\le d_+(r)^{-\alpha}$ and $\int_{I_l}d_+^{-\alpha}\lesssim1$.
As $t+r\ge84$ on the cross terms, $(t+r)^{-1}\lesssim(1+k+l)^{-1}$.
Minkowski's inequality now gives in both directions
\[
 b_l\lesssim\sum_{k\ge0}\frac{a_k}{1+l+k}
 \le \frac{1}{1+l}\sum_{k\le l}a_k+\sum_{k>l}\frac{a_k}{1+k}.
\]
The discrete Hardy inequality and its dual, followed by monotone
convergence from finite sums, bound both absolute cross terms in
$L^p(w_-)$. This proves Theorem~\ref{thm:threshold}. Reflecting $A$
as well restores the obstruction since
$\Omega(\theta',-\theta_n)=\Omega(\theta',\theta_n)$.

\section*{Acknowledgments}
This work was supported by the National Natural Science
Foundation of China (Grant Nos. 12671124, 12271483).

\medskip
\noindent\textbf{Declaration of AI use.}
Under the authors' direction, AI helped develop and check examples, the weight comparison and Proposition~\ref{prop:equi}, check
the English and the \LaTeX{} source. All three authors reviewed
and verified the AI-assisted content and take full responsibility for the
accuracy, integrity and originality of the final manuscript.

\medskip
\noindent\textbf{Conflict of interest.}
The authors declare no conflict of interest.

\end{document}